\documentclass[11pt]{amsart}
\usepackage[left=2.3cm, top=2.3cm,bottom=2.3cm,right=2.3cm]{geometry}
\usepackage[T1]{fontenc}
\usepackage[utf8]{inputenc}
\usepackage{amsmath,amssymb,amsthm}
\usepackage{mathtools}
\usepackage{mathrsfs}
\usepackage{bm}
\usepackage{enumitem}
\usepackage[hidelinks]{hyperref}
\usepackage{graphicx}
\usepackage{subcaption}
\usepackage{newtxtext,newtxmath}
\usepackage{microtype}
\usepackage{booktabs,tabularx,array}
\usepackage{xcolor,fancyhdr}

\numberwithin{equation}{section}
\allowdisplaybreaks[2]

\newtheorem{theorem}{Theorem}[section]
\newtheorem{proposition}[theorem]{Proposition}
\newtheorem{lemma}[theorem]{Lemma}
\newtheorem{corollary}[theorem]{Corollary}
\theoremstyle{definition}
\newtheorem{definition}[theorem]{Definition}
\newtheorem{example}[theorem]{Example}
\theoremstyle{remark}
\newtheorem{remark}[theorem]{Remark}
\newcommand{\R}{\mathbb R}

\newcommand{\E}{\mathbb E}
\newcommand{\PP}{\mathbb P}
\newcommand{\eee}{\mathrm e}
\newcommand{\dd}{\mathop{}\!\mathrm d}

\newcommand{\eqD}{\stackrel{\mathrm d}{=}}
\DeclareMathOperator{\Var}{Var}

\newcommand{\ip}[2]{\langle #1,#2\rangle}
\newcommand{\norm}[1]{\lVert #1\rVert}
\newcommand{\abs}[1]{\lvert #1\rvert}

\newcommand{\Circ}{\mathrm{Circ}}
\newcommand{\CC}{\mathrm{C}}
\newcommand{\GW}{\mathcal{W}}

\begin{document}

\title{Extremal properties of circular cones}
\author{Zakhar Kabluchko}
\address{
Zakhar Kabluchko:
Institut f\"ur Mathematische Stochastik,
Universit\"at M\"unster,
Orl\'eans-Ring 10,
48149 M\"unster, Germany}
\email{zakhar.kabluchko@uni-muenster.de}

\date{\today}

\begin{abstract}
Fix $d\geq2$. Every closed convex cone $C\subseteq\mathbb R^d$ has associated conic intrinsic volumes $\upsilon_0(C),\ldots,\upsilon_d(C)$, which are nonnegative and sum to one. They define an integer-valued random variable $V_C$ by $\mathbb P\{V_C=k\}=\upsilon_k(C)$, $k\in \{0,\ldots, d\}$. Its mean $\delta(C)=\mathbb E V_C$ is known as the statistical dimension of $C$.

We prove that, at fixed statistical dimension, several natural functionals of $V_C$ are maximized by circular cones, that is, cones consisting of all  vectors whose angle with a fixed ray does not exceed a prescribed value in $[0,\pi/2]$. More precisely, for every closed convex cone $C$ other than $\{0\}$ and $\mathbb R^d$ (which we exclude from all constrained problems), the random variable $V_C$ is dominated in convex order by the intrinsic-volume variable of a circular cone with statistical dimension $\delta(C)$. In particular, circular cones maximize the variance of $V_C$ at fixed statistical dimension. Moreover, the unrestricted maximum of the variance of $V_C$ is attained by Lorentz cones, that is, circular cones with half-angle $\pi/4$.

Let $g$ be a standard Gaussian vector in $\mathbb R^d$, and let $\Pi_C:\mathbb R^d \to C$ denote the metric projection onto $C$. For every $q>0$, we prove that the random variable $\|\Pi_C(g)\|^q$ is maximized in convex order by a circular cone among all closed convex cones with fixed $\mathbb E\|\Pi_C(g)\|^q$. The same result holds when $g$ is replaced by a random vector uniformly distributed on the unit sphere. We also prove that circular cones maximize $\|\mathbb E\Pi_C(g)\|$ at fixed statistical dimension, whereas the unrestricted maximum is again attained by Lorentz cones. In all these results, equality is attained only by the corresponding circular cones.
\end{abstract}



\maketitle

\section{Introduction and main results}
\label{sec:introduction}

\subsection{Conic intrinsic volumes and statistical dimension}
\label{subsec:intrinsic-volumes}

Throughout the paper, a closed convex cone in $\R^d$ is a nonempty
closed set $C\subseteq\R^d$ such that $\lambda x+\mu y\in C$ for
all $x,y\in C$ and $\lambda,\mu\geq0$. Unless stated otherwise, we assume that $d\geq2$.

With every closed convex cone $C$ one associates a sequence of numbers
$\upsilon_0(C),\ldots,\upsilon_d(C)$, called its \emph{conic
intrinsic volumes}. For a polyhedral cone, the $k$th conic intrinsic volume can be defined by summing, over all its $k$-dimensional faces, the products of the solid angles of the faces and their normal cones, each computed in its own linear span.
For an arbitrary
closed convex cone, the intrinsic volumes are defined by continuity
with respect to the Hausdorff distance between the intersections
of cones with the closed Euclidean
unit ball $\mathbb B^d$. This distance induces the same topology
as the angular Hausdorff distance used in \cite[Section~7.3]{MT14}.
For precise definitions and background on conic intrinsic volumes, we refer to \cite{Amelunxen11,AmelunxenLotz17,ALMT14,MT14} and \cite[Section~6.5]{SchneiderWeil08}. A systematic account of the geometry and probability of convex cones, including the theory of conic intrinsic volumes, is given in Schneider's monograph \cite{Schneider22}. For the continuity of conic intrinsic volumes, see \cite[Proposition~8.2]{MT14}.

The conic intrinsic volumes are nonnegative and sum to one.
They therefore define an integer-valued random variable $V_C$ by
\begin{equation}\label{eq:intrinsic-variable}
 \PP\{V_C=k\}=\upsilon_k(C),\qquad k=0,\ldots,d.
\end{equation}
We call $V_C$ the \emph{conic intrinsic-volume random variable}
of $C$. Its distribution is invariant under orthogonal transformations
of the cone. If $L\subseteq\R^d$ is a linear subspace, then
$V_L=\dim L$ almost surely. For every closed convex cone $C$ that is
not a linear subspace, the conic Gauss--Bonnet relation states that
\begin{equation}\label{eq:gauss-bonnet}
 \PP\{V_C\text{ is even}\}
 =\PP\{V_C\text{ is odd}\}=\frac12.
\end{equation}
The \emph{polar cone} of $C$ is defined by
\[
 C^\circ=\{y\in\R^d:\ip{x}{y}\leq0\text{ for all }x\in C\}.
\]
The intrinsic volumes satisfy
$\upsilon_k(C^\circ)=\upsilon_{d-k}(C)$ for $k=0,\ldots,d$, or,
equivalently,
\begin{equation}\label{eq:intrinsic-variable-polarity}
 V_{C^\circ}\eqD d-V_C,
\end{equation}
where $\eqD$ denotes equality in distribution. The endpoint intrinsic
volumes have a direct geometric interpretation:
\begin{equation}\label{eq:solid-angles}
 \upsilon_d(C)=\sigma(C\cap \mathbb S^{d-1}),\qquad
 \upsilon_0(C)=\sigma(C^\circ\cap \mathbb S^{d-1}),
\end{equation}
where $\sigma$ is the normalized spherical measure on the unit sphere
$\mathbb S^{d-1}\subseteq\R^d$. Thus $\upsilon_d(C)$ and $\upsilon_0(C)$
are the solid angles of the cone and of its polar, respectively.
See \cite{ALMT14,MT14,Schneider22} for these classical properties.

We denote the expectation and the variance of $V_C$ by
\begin{equation}\label{eq:mean-variance}
 \delta(C)=\E V_C,\qquad \tau^2(C)=\Var(V_C).
\end{equation}
The mean $\delta(C)$ is called the \emph{statistical dimension} of $C$;
see \cite[Definition~2.2]{ALMT14}. It extends the usual notion of
dimension from linear subspaces to closed convex cones, since
$\delta(L)=\dim L$ for every linear subspace $L$. By
\eqref{eq:intrinsic-variable-polarity}, we have
\begin{equation}\label{eq:mean-variance-polarity}
 \delta(C^\circ)=d-\delta(C),\qquad
 \tau^2(C^\circ)=\tau^2(C).
\end{equation}

The conic intrinsic-volume distribution plays an important role in
high-dimensional convex geometry and random convex optimization;
see, in particular, \cite{ALMT14,MT14,GNP17}. A fundamental result of
McCoy and Tropp \cite[Theorem~4.5]{MT14} is the variance bound
\begin{equation}\label{eq:variance-bound}
 \tau^2(C)\leq 2\min\{\delta(C),d-\delta(C)\}.
\end{equation}

It is natural to ask for the sharp upper bound on the variance of $V_C$
in a fixed ambient dimension $d$ and at a prescribed statistical dimension,
and to characterize all cones attaining this bound.
Lotz~\cite[p.~2222]{Lotz15} asked whether circular cones maximize
the variance at fixed statistical dimension, and
Amelunxen~\cite{Amelunxen18conivol} subsequently conjectured that they do.
More generally, one may ask whether a single
cone of the prescribed statistical dimension maximizes the expectation
of every convex function of the intrinsic-volume random variable.

\subsection{Circular cones}
\label{subsec:circular-cones}
In the present paper, we investigate these and several related
extremal problems for conic intrinsic volumes and metric projections of Gaussian vectors onto closed convex cones. A common feature of the problems considered
here is that their solutions are often given by circular cones. Before
formulating our main results, we recall the definition and some basic
properties of these cones.

\begin{definition}
For $\alpha\in[0,\pi/2]$, the \emph{circular cone} in $\R^d$ with
half-opening angle $\alpha$ is defined by
\begin{equation}\label{eq:circular-cone}
 \Circ_d(\alpha)=\{x\in\R^d:x_1\geq\norm{x}\cos\alpha\}.
\end{equation}
The intersection of this cone with $\mathbb S^{d-1}$ is the closed spherical
cap of angular radius $\alpha$ centered at the first standard basis
vector $e_1$. We also call any cone obtained from $\Circ_d(\alpha)$
by an orthogonal transformation a circular cone
of half-opening angle $\alpha$.
\end{definition}

At the two endpoints $\alpha =0$ and $\alpha = \pi/2$, we have
$\Circ_d(0)=\R_+e_1$ and
$\Circ_d(\pi/2)=\{x\in\R^d:x_1\geq0\}$.
The polar of a circular cone is a reflected circular cone with
complementary half-opening angle:
\begin{equation}\label{eq:circular-cone-polarity}
 (\Circ_d(\alpha))^\circ=-\Circ_d(\pi/2-\alpha).
\end{equation}
The intrinsic volumes of circular cones are known explicitly.
For $\alpha\in[0,\pi/2]$ and $k=1,\ldots,d-1$, we have
\begin{equation}\label{eq:circular-intrinsic-volumes}
 \upsilon_k(\Circ_d(\alpha))
 =
 \frac{\Gamma(d/2)}
 {2\Gamma((k+1)/2)\Gamma((d-k+1)/2)}
 \sin^{k-1}\alpha\,\cos^{d-k-1}\alpha;
\end{equation}
see \cite[Example~4.4.8]{Amelunxen11} and
\cite[Appendix~D, (D.2)]{ALMT14}.
Here we use the convention $0^0=1$. In view of \eqref{eq:solid-angles}, the
last intrinsic volume is the normalized area of a spherical cap,
\begin{equation}\label{eq:circular-solid-angle}
 \upsilon_d(\Circ_d(\alpha))
 =\frac{\Gamma(d/2)}{\sqrt\pi\,\Gamma((d-1)/2)}
 \int_0^\alpha\sin^{d-2}\beta\,\dd\beta.
\end{equation}
The zeroth intrinsic volume is obtained from polarity:
\begin{equation}\label{eq:circular-polar-solid-angle}
 \upsilon_0(\Circ_d(\alpha))
 =\upsilon_d(\Circ_d(\pi/2-\alpha))
 =\frac{\Gamma(d/2)}
 {\sqrt{\pi}\,\Gamma((d-1)/2)}
 \int_0^{\pi/2-\alpha}
       \sin^{d-2}\beta\,\dd\beta.
\end{equation}

The statistical dimension can be computed from these formulas
using $\delta(C)=\sum_{k=0}^d k\upsilon_k(C)$. The following integral
representation is particularly convenient; it is a rearrangement of
\cite[Appendix~D, (D.1)]{ALMT14}:
\begin{equation}\label{eq:circular-cone-statdim}
 \delta(\Circ_d(\alpha))
 =\frac{d\Gamma(d/2)}{\sqrt\pi\,\Gamma((d-1)/2)}
 \left(
 \int_0^\alpha\sin^{d-2}\beta\,\dd\beta
 +\int_0^{\pi/2}\sin^{d-2}(\alpha+\beta)
                  \cos^2\beta\,\dd\beta
 \right).
\end{equation}

The map $\alpha\mapsto\delta(\Circ_d(\alpha))$ is continuous by
\eqref{eq:circular-cone-statdim} and strictly increasing because
$\Circ_d(\alpha)\subsetneq\Circ_d(\beta)$ whenever
$0\leq\alpha<\beta\leq\pi/2$, and statistical dimension
is strictly increasing under strict cone inclusion
(see Remark~\ref{rem:strict_increasing_dimension}).
Since a ray has statistical dimension $1/2$ and, by polarity,
a halfspace through the origin has statistical dimension
$d-1/2$, the map $\alpha\mapsto\delta(\Circ_d(\alpha))$ is a bijection from $[0,\pi/2]$
onto $[1/2,d-1/2]$.

Every closed convex cone $C\subseteq \R^d$ other than $\{0\}$ and $\R^d$
contains a ray and is contained in a halfspace through
the origin. Consequently,
\begin{equation}\label{eq:statistical-dimension-range}
 \frac12\leq\delta(C)\leq d-\frac12,
 \qquad C\notin\{\{0\},\R^d\},
\end{equation}
where equality holds only for rays and halfspaces,
respectively. Since $\delta(\{0\})=0$ and
$\delta(\R^d)=d$, the set of all attainable statistical
dimensions of closed convex cones in $\R^d$ is
$\{0\}\cup[1/2,d-1/2]\cup\{d\}$.

For $\delta\in[1/2,d-1/2]$, we denote by $\CC_d(\delta)$ the
circular cone $\Circ_d(\alpha)$ with half-opening angle $\alpha$
uniquely determined by the condition
\begin{equation}\label{eq:matched-statistical-dimension}
 \delta(\CC_d(\delta))=\delta.
\end{equation}
Thus $\Circ_d(\alpha)$, with $\alpha\in[0,\pi/2]$,
and $\CC_d(\delta)$, with $\delta\in[1/2,d-1/2]$,
parametrize the same family of circular cones, the former
by half-opening angle and the latter by statistical dimension. By \eqref{eq:mean-variance-polarity} and
\eqref{eq:circular-cone-polarity}, we have
\[
 \delta(\Circ_d(\alpha))+\delta(\Circ_d(\pi/2-\alpha))=d,
 \qquad
 (\CC_d(\delta))^\circ=-\CC_d(d-\delta).
\]
In particular, the \emph{Lorentz cone}, denoted by $\Lambda_d$,
is the circular cone of half-opening angle $\pi/4$ and has
statistical dimension $d/2$:
\begin{equation}\label{eq:lorentz-cone}
 \Lambda_d:=\Circ_d(\pi/4)=\CC_d(d/2).
\end{equation}

\subsection{Extremal problems at prescribed statistical dimension:
convex order, variance, and solid angles}
\label{subsec:extrema-fixed-statdim}

We now fix the ambient dimension $d$ and the statistical dimension, and
ask which closed convex cones maximize natural functionals of the
conic intrinsic-volume random variable, such as its variance. We show
that circular cones simultaneously maximize the expectation of every
convex function of this random variable. This assertion is conveniently
formulated using the notion of convex order, which we first recall.

\begin{definition}
Two integrable random variables $X$ and $Y$ are said to be ordered
in the \emph{convex order}, written $X\leq_{\mathrm{cx}}Y$, if
\begin{equation}\label{eq:convex-order-definition}
 \E\varphi(X)\leq\E\varphi(Y)
\end{equation}
for every convex function $\varphi:\R\to\R$ for which the
expectations exist.
\end{definition}

Taking $\varphi(x)=x$ and $\varphi(x)=-x$ shows
that convex order implies equality of the means. Thus convex order
compares the dispersion of random variables with the same expectation.
For integrable random variables with equal expectations, it admits the
equivalent characterization
\begin{equation}\label{eq:convex-order-positive-parts}
 X\leq_{\mathrm{cx}}Y
 \quad\Longleftrightarrow\quad
 \E(X-t)_+\leq\E(Y-t)_+
 \quad\text{for every }t\in\R,
\end{equation}
where $x_+=\max\{x,0\}$; see
\cite[Section~3.A.1]{ShakedShanthikumar07}.

Our first main result identifies the greatest conic intrinsic-volume
distribution in convex order at a prescribed statistical dimension.

\begin{theorem}[Convex order at prescribed statistical dimension]
\label{thm:intrinsic-volume-convex-order}
Let $C\subseteq\R^d$ be a closed convex cone other than $\{0\}$
and $\R^d$, and put $\delta=\delta(C)$. Then
\begin{equation}\label{eq:intrinsic-volume-convex-order}
 V_C\leq_{\mathrm{cx}}V_{\CC_d(\delta)}.
\end{equation}
Moreover, if $C$ is not circular, then
\begin{equation}\label{eq:intrinsic-volume-strict-positive-parts}
 \E(V_C-t)_+
 <\E(V_{\CC_d(\delta)}-t)_+,
 \qquad 0<t<d.
\end{equation}
Furthermore, for every convex function $\varphi:\R\to\R$
whose restriction to $\{0,\ldots,d\}$ is not affine,
the inequality
\begin{equation}\label{eq:intrinsic-volume-convex-tests}
 \E\varphi(V_C)\leq\E\varphi(V_{\CC_d(\delta)})
\end{equation}
is strict unless $C$ is circular, in which case equality holds.
\end{theorem}

If the restriction of the test function to $\{0,\ldots,d\}$ is
affine, its expectations agree automatically because the statistical
dimensions agree. Since the variables take values in
$\{0,\ldots,d\}$, only the values of the test function at these
integers matter. In particular, strict convexity of the test function
is not required for the equality characterization.  The proof of Theorem~\ref{thm:intrinsic-volume-convex-order}
is given in Section~\ref{sec:intrinsic-volume-convex-order}.

Taking $\varphi(x)=x^2$ in
Theorem~\ref{thm:intrinsic-volume-convex-order}, we obtain an
affirmative answer to Lotz's question and prove the variance
conjecture stated in the documentation of the R package
\texttt{conivol}~\cite{Amelunxen18conivol}.

\begin{corollary}[Variance at prescribed statistical dimension]
\label{cor:variance-fixed-statdim}
Let $C\subseteq\R^d$ be a closed convex cone other than $\{0\}$
and $\R^d$, and put $\delta=\delta(C)$. Then
\begin{equation}\label{eq:variance-fixed-statdim}
 \tau^2(C)\leq\tau^2(\CC_d(\delta)).
\end{equation}
Equality holds if and only if $C$ is circular.
\end{corollary}

Other direct consequences of
Theorem~\ref{thm:intrinsic-volume-convex-order} are the
exponential-moment inequalities
\begin{equation}\label{eq:exponential-moments-fixed-statdim}
 \E\eee^{t(V_C-\delta)}
 \leq\E\eee^{t(V_{\CC_d(\delta)}-\delta)},
 \qquad t\in\R,
\end{equation}
and the absolute central moment inequalities
\begin{equation}\label{eq:central-moments-fixed-statdim}
 \E\abs{V_C-\delta}^p
 \leq\E\abs{V_{\CC_d(\delta)}-\delta}^p,
 \qquad p\geq1.
\end{equation}
Here $C$ and $\delta$ are as in
Corollary~\ref{cor:variance-fixed-statdim}. Equality in
\eqref{eq:exponential-moments-fixed-statdim} for any $t\neq0$,
or in \eqref{eq:central-moments-fixed-statdim} for any $p\geq1$,
holds if and only if $C$ is circular. This includes $p=1$, since
the function $x\mapsto\abs{x-\delta}$ is not affine on
$\{0,\ldots,d\}$ when $0<\delta<d$.

The following corollary shows that, at a prescribed
statistical dimension, circular cones simultaneously
maximize the solid angles of a cone and its polar.

\begin{corollary}[Solid angles at prescribed statistical dimension]
\label{cor:solid-angles-fixed-statdim}
Let $C\subseteq\R^d$ be a closed convex cone other than $\{0\}$
and $\R^d$, and put $\delta=\delta(C)$. Then
\begin{equation}\label{eq:solid-angles-fixed-statdim}
 \upsilon_d(C)\leq\upsilon_d(\CC_d(\delta)),
 \qquad
 \upsilon_0(C)\leq\upsilon_0(\CC_d(\delta)).
\end{equation}
Equality in either inequality holds if and only if $C$ is circular.
\end{corollary}

\begin{proof}
Since $V_C$ takes values in $\{0,\ldots,d\}$, we have
\[
 \upsilon_d(C)=\E(V_C-(d-1))_+,
 \qquad
 \upsilon_0(C)=\E(1-V_C)_+.
\]
Both test functions are convex and have nonaffine restrictions to
$\{0,\ldots,d\}$. The inequalities \eqref{eq:solid-angles-fixed-statdim} and their equality cases
therefore follow from
Theorem~\ref{thm:intrinsic-volume-convex-order}.
\end{proof}

\subsection{The Lorentz cone maximizes intrinsic-volume variance}
\label{subsec:lorentz-variance-maximum}

We now consider the problem of maximizing the variance of the conic
intrinsic-volume random variable over all closed convex cones in a
fixed ambient dimension, without prescribing the statistical
dimension. For circular cones, polarity gives
\[
 \tau^2(\Circ_d(\alpha))
 =\tau^2(\Circ_d(\pi/2-\alpha)),
 \qquad 0\leq\alpha\leq\pi/2.
\]
Thus the variance is symmetric about $\alpha=\pi/4$. The following
theorem establishes strict monotonicity on either side of this angle.

\begin{theorem}[Intrinsic-volume variance of circular cones]
\label{thm:circular-variance-monotonicity}
For every $d\geq2$, the function
\[
 [0,\pi/2]\ni\alpha\longmapsto\tau^2(\Circ_d(\alpha))
\]
is strictly increasing on $[0,\pi/4]$ and strictly decreasing on
$[\pi/4,\pi/2]$.
\end{theorem}

The proof of Theorem~\ref{thm:circular-variance-monotonicity}
is given in Section~\ref{sec:circular-variance}. The following corollary identifies the unrestricted maximum
of the intrinsic-volume variance and characterizes its maximizers.

\begin{corollary}[Variance maximization by Lorentz cones]
\label{cor:lorentz-variance-maximum}
For every closed convex cone $C\subseteq\R^d$, where $d\geq2$,
\begin{equation}\label{eq:lorentz-variance-maximum}
 \tau^2(C)\leq\tau^2(\Lambda_d),
\end{equation}
where $\Lambda_d=\Circ_d(\pi/4)$ is the Lorentz cone.
Equality holds if and only if $C$ can be obtained from
$\Lambda_d$ by an orthogonal transformation.
\end{corollary}

\begin{proof}
Suppose first that $C\notin\{\{0\},\R^d\}$, and put
$\delta=\delta(C)$. Corollary~\ref{cor:variance-fixed-statdim} and
Theorem~\ref{thm:circular-variance-monotonicity} yield
\[
 \tau^2(C)\leq\tau^2(\CC_d(\delta))\leq\tau^2(\Lambda_d).
\]
Equality in the second inequality forces $\CC_d(\delta)=\Lambda_d$,
and hence $\delta=d/2$, while equality in the first forces $C$ to
be circular. Conversely, every cone obtained from $\Lambda_d$ by an orthogonal transformation
attains equality. The cones $\{0\}$ and $\R^d$ have variance zero,
whereas $\tau^2(\Lambda_d)>0$, so neither is a maximizer.
\end{proof}

The sharp bound in Corollary~\ref{cor:lorentz-variance-maximum}
has the following explicit form.

\begin{proposition}[The maximal intrinsic-volume variance]
\label{prop:lorentz-variance-exact}
For every $d\geq2$,
\begin{equation}\label{eq:lorentz-variance-exact}
 \tau^2(\Lambda_d)
 =\frac{d-2}{2}
 +\frac{d(d+2)\Gamma(d/2)}
 {2\sqrt\pi\,\Gamma((d-1)/2)}
 \int_0^{\pi/4}\cos^2(2\beta)\sin^{d-2}\beta\,\dd\beta.
\end{equation}
\end{proposition}
The proof of Proposition~\ref{prop:lorentz-variance-exact}
is given in Section~\ref{sec:circular-variance}. The calculations of McCoy and
Tropp~\cite[Subsection~6.3.1]{MT14} give the asymptotic formula
\begin{equation}\label{eq:lorentz-variance-asymptotic}
 \tau^2(\Lambda_d)=\frac{d-2}{2}+o(1),
 \qquad d\to\infty.
\end{equation}
Corollary~\ref{cor:lorentz-variance-maximum} identifies this as
the asymptotic behavior of the largest possible intrinsic-volume
variance in dimension $d$.

\subsection{Extremal properties of metric projection lengths}
\label{subsec:metric-projection-lengths}

For a closed convex cone $C\subseteq\R^d$, let
\[
 \Pi_C(x)=\operatorname*{arg\,min}_{y\in C}\norm{x-y},
 \qquad x\in\R^d,
\]
denote the metric projection onto $C$. Let $g$ be a standard Gaussian
vector in $\R^d$, and let $U$ be uniformly distributed on $\mathbb S^{d-1}$.
The lengths of the metric projections of these random vectors are
closely related to the conic intrinsic volumes. In particular, the
master Steiner formula gives the representation
\begin{equation}\label{eq:projection-chi-square-mixture}
 \norm{\Pi_C(g)}^2\eqD\sum_{j=1}^{V_C}Z_j^2,
\end{equation}
where $Z_1,\ldots,Z_d$ are independent standard Gaussian random
variables, independent of $V_C$, and the empty sum is zero; see
\cite[Corollary~3.2]{MT14}.
Consequently, as observed by McCoy and
Tropp~\cite[Propositions~4.3 and~4.4]{MT14},
\begin{equation}\label{eq:projection-mean-variance}
 \E\norm{\Pi_C(g)}^2=\delta(C),
 \qquad
 \Var\bigl(\norm{\Pi_C(g)}^2\bigr)=2\delta(C)+\tau^2(C).
\end{equation}
\begin{remark}\label{rem:strict_increasing_dimension}
Equation \eqref{eq:projection-mean-variance} shows that statistical dimension
is strictly increasing under strict cone inclusion. More precisely, if $C\subsetneq D$ are closed convex
cones in $\R^d$, then $\delta(C)<\delta(D)$.
Indeed, Moreau's decomposition gives
\[
 \norm{\Pi_C(x)}^2
 =\norm{x}^2-\operatorname{dist}(x,C)^2.
\]
If $C\subsetneq D$, then
$\operatorname{dist}(x,D)\leq\operatorname{dist}(x,C)$
for every $x\in\R^d$, with strict inequality on a
nonempty open set: it suffices to take a neighborhood of
any point in $D\setminus C$. Since standard Gaussian measure
assigns positive probability to every nonempty open set,
we obtain $\delta(C)<\delta(D)$.
\end{remark}

Thus prescribing the statistical dimension fixes the second moment
of the metric projection length. Our next comparison theorem allows
any positive moment to be prescribed.

For each $q>0$, the function
\[
 [0,\pi/2]\ni\alpha\longmapsto
 \E\norm{\Pi_{\Circ_d(\alpha)}(g)}^q
\]
is continuous and strictly increasing.
Indeed, strict monotonicity follows from strict inclusion of circular
cones and Lemma~\ref{lem:strict-projection-moment-monotonicity}.
Continuity will be established in
Subsection~\ref{subsec:projection-spherical-neighborhoods}.

Every closed convex cone other
than $\{0\}$ and $\R^d$ contains a ray and is contained in a
halfspace through the origin. Its $q$th projection moment therefore
lies between the corresponding moments of these two endpoint cones.
For $s$ in this interval, we denote by $\CC_d^{(q)}(s)$ the circular
cone $\Circ_d(\alpha)$ whose half-opening angle $\alpha$ is uniquely
determined by
\begin{equation}\label{eq:matched-projection-moment}
 \E\norm{\Pi_{\CC_d^{(q)}(s)}(g)}^q=s.
\end{equation}
This extends our earlier notation: $\CC_d^{(2)}(\delta)=\CC_d(\delta)$.

\begin{theorem}[Convex order of metric projection lengths]
\label{thm:projection-length-convex-order}
Let $d\geq2$, let $q>0$, and let $C\subseteq\R^d$ be a closed
convex cone other than $\{0\}$ and $\R^d$. Put
$s=\E\norm{\Pi_C(g)}^q$. Then
\begin{equation}\label{eq:projection-length-convex-order}
  \norm{\Pi_C(U)}^q
  \leq_{\mathrm{cx}}\norm{\Pi_{\CC_d^{(q)}(s)}(U)}^q,
  \qquad
  \norm{\Pi_C(g)}^q
  \leq_{\mathrm{cx}}\norm{\Pi_{\CC_d^{(q)}(s)}(g)}^q.
\end{equation}
Moreover, if $C$ is not circular, then
\begin{align}
 \E\bigl(\norm{\Pi_C(U)}^q-t\bigr)_+
 &<\E\bigl(\norm{\Pi_{\CC_d^{(q)}(s)}(U)}^q-t\bigr)_+,
 &&0<t<1,
 \label{eq:spherical-projection-strict-positive-parts}\\
 \E\bigl(\norm{\Pi_C(g)}^q-t\bigr)_+
 &<\E\bigl(\norm{\Pi_{\CC_d^{(q)}(s)}(g)}^q-t\bigr)_+,
 &&t>0.
 \label{eq:gaussian-projection-strict-positive-parts}
\end{align}
Equality in distribution in either comparison in \eqref{eq:projection-length-convex-order} holds if and only if
$C$ is circular. For either comparison, equality of expectations for
any strictly convex test function on $[0,\infty)$, provided both
expectations are finite, also holds if and only if $C$ is circular.
\end{theorem}

The same circular cone occurs in both comparisons. Indeed, the radial
decomposition of a standard Gaussian vector allows us to write
$g=\rho U$, where $\rho=\norm{g}$ is independent of $U$. By the
positive homogeneity of metric projections onto cones,
\begin{equation}\label{eq:gaussian-spherical-projection-moments}
 \E\norm{\Pi_C(g)}^q
 =\E\rho^q\,\E\norm{\Pi_C(U)}^q.
\end{equation}
Matching Gaussian moments is therefore equivalent to matching
spherical moments. The spherical comparison will be proved using
spherical neighborhood isoperimetry. The Gaussian comparison then
follows because multiplication by the independent integrable
factor $\rho^q$ preserves convex order. The proof of Theorem~\ref{thm:projection-length-convex-order}
is given in Section~\ref{sec:projection-length-convex-order}.

Theorem~\ref{thm:projection-length-convex-order} gives a complete comparison of positive moments of the random variables $\|\Pi_C(g)\|$ and $\|\Pi_C(U)\|$:
at a prescribed positive moment of the metric projection length,
circular cones maximize all higher moments and minimize all lower
positive moments.

\begin{corollary}[Moments of metric projection lengths]
\label{cor:projection-length-moments}
Under the assumptions of Theorem~\ref{thm:projection-length-convex-order},
\begin{equation}\label{eq:projection-length-moment-extrema}
 \begin{aligned}
  \E\norm{\Pi_C(g)}^p
  &\leq\E\norm{\Pi_{\CC_d^{(q)}(s)}(g)}^p,
  &&p>q,\\
  \E\norm{\Pi_C(g)}^p
  &\geq\E\norm{\Pi_{\CC_d^{(q)}(s)}(g)}^p,
  &&0<p<q.
 \end{aligned}
\end{equation}
Equality in either inequality holds if and only if $C$ is circular.
The same assertions hold with $U$ in place of $g$ in
\eqref{eq:projection-length-moment-extrema}, with $s$ unchanged.
\end{corollary}

\begin{proof}
By Lemma~\ref{lem:strictly-convex-test-equality} below, both comparisons in
Theorem~\ref{thm:projection-length-convex-order} hold for convex test
functions on $[0,\infty)$ whenever the expectations are finite.
For $p>q$, use the strictly convex function $x\mapsto x^{p/q}$.
For $0<p<q$, use the strictly convex function $x\mapsto -x^{p/q}$.
All relevant moments are finite since $\|\Pi_C(x)\| \leq \|x\|$.
\end{proof}

The case $q=2$, $p=1$ has a geometric interpretation in terms of
Gaussian width. For a nonempty bounded set $T\subseteq\R^d$, we
define its \emph{Gaussian width} by
\begin{equation}\label{eq:gaussian-width-definition}
 \GW(T)=\E\sup_{y\in T}\ip{g}{y}.
\end{equation}

For cones, we will always apply this functional to the intersection
with the closed unit ball $\mathbb B^d$. In this setting, Gaussian width is related to
metric projections by the following identity.

\begin{lemma}[Gaussian width and metric projections]
\label{lem:gaussian-width-projection}
For every closed convex cone $C\subseteq\R^d$,
\begin{equation}\label{eq:gaussian-width-projection}
 \GW(C\cap\mathbb B^d)=\E\norm{\Pi_C(g)}.
\end{equation}
\end{lemma}

\begin{proof}
By Moreau's decomposition, for every $x\in\R^d$ and
$y\in C\cap\mathbb B^d$,
\[
 \ip{x}{y}
 =\ip{\Pi_C(x)}{y}+\ip{\Pi_{C^\circ}(x)}{y}
 \leq\ip{\Pi_C(x)}{y}
 \leq\norm{\Pi_C(x)};
\]
see \cite[Section~7.1]{MT14}.
Equality is attained at
$y=\Pi_C(x)/\norm{\Pi_C(x)}$ if $\Pi_C(x)\neq0$,
and at $y=0$ otherwise. Consequently,
\begin{equation}\label{eq:projection-support-identity}
 \sup_{y\in C\cap\mathbb B^d}\ip{x}{y}
 =\norm{\Pi_C(x)}.
\end{equation}
Taking Gaussian expectations completes the proof.
\end{proof}

\begin{corollary}[Gaussian width and metric projection variance
at prescribed statistical dimension]
\label{cor:width-projection-variance}
Let $C\subseteq\R^d$ be a closed convex cone other than $\{0\}$
and $\R^d$, and put $\delta=\delta(C)$. Then
\begin{equation}\label{eq:width-projection-variance}
\GW(C\cap\mathbb B^d)
  \geq\GW(\CC_d(\delta)\cap\mathbb B^d),
  \qquad
  \Var\bigl(\norm{\Pi_C(g)}\bigr)
  \leq\Var\bigl(\norm{\Pi_{\CC_d(\delta)}(g)}\bigr).
\end{equation}
Equality in either inequality holds if and only if $C$ is circular.
\end{corollary}

\begin{proof}
The width inequality follows from
Corollary~\ref{cor:projection-length-moments} with $q=2$ and $p=1$.
The variance inequality and its equality case then follow from $\Var\bigl(\norm{\Pi_C(g)}\bigr)=\delta(C)-\GW(C\cap\mathbb B^d)^2$.
\end{proof}

Theorem~\ref{thm:projection-length-convex-order} also provides an
independent proof of Corollary~\ref{cor:variance-fixed-statdim}.
Indeed, the Gaussian assertion of Theorem~\ref{thm:projection-length-convex-order} with $q=2$ gives
\[
 \Var\bigl(\norm{\Pi_C(g)}^2\bigr)
 \leq\Var\bigl(\norm{\Pi_{\CC_d(\delta)}(g)}^2\bigr),
\]
with equality only for circular cones. Subtracting $2\delta$ and
using \eqref{eq:projection-mean-variance} yields the intrinsic-volume
variance inequality. This argument is independent of
Theorem~\ref{thm:intrinsic-volume-convex-order}.

The case $q=1$ of Theorem~\ref{thm:projection-length-convex-order} concerns prescribed Gaussian width. Writing
$w=\GW(C\cap\mathbb B^d)$, we obtain
\begin{equation}\label{eq:projection-convex-order-fixed-width}
 \norm{\Pi_C(g)}
 \leq_{\mathrm{cx}}\norm{\Pi_{\CC_d^{(1)}(w)}(g)}.
\end{equation}
Consequently, circular cones maximize statistical dimension and the
variance of the metric projection length at prescribed Gaussian
width. In particular,
\[
 \delta(C)\leq\delta(\CC_d^{(1)}(w)),
\]
with equality if and only if $C$ is circular.

\subsection{Extremal properties of mean metric projections}
\label{subsec:mean-metric-projections}

We now consider the expectation of the vector-valued metric projection
itself. For a closed convex cone $C\subseteq\R^d$, put
\begin{equation}\label{eq:mean-metric-projection}
 m_C=\E\Pi_C(g)\in \R^d,
\end{equation}
where $g$ is a standard Gaussian vector in $\R^d$. The norm of $m_C$ is
closely related to the intrinsic-volume variance:
\begin{equation}\label{eq:mean-norm-variance-comparison}
 \frac43\norm{m_C}^2\leq\tau^2(C)\leq2\norm{m_C}^2.
\end{equation}
The upper bound is due to Goldstein, Nourdin, and Peccati
\cite[Theorem~4.1]{GNP17}, while the lower bound is established in
\cite[Proposition~5.13]{Kabluchko26CLT}. Moreover,
\begin{equation}\label{eq:mean-zero-subspace}
 m_C=0
 \quad\Longleftrightarrow\quad
 C\text{ is a linear subspace};
\end{equation}
see \cite[Remark~4.1(b)]{GNP17}. These connections motivate the
corresponding extremal problems for $\norm{m_C}$.

Taking expectations in Moreau's decomposition gives
$m_{C^\circ}=-m_C$. Since $m_{-C}=-m_C$ by Gaussian symmetry,
we also have
\begin{equation}\label{eq:mean-projection-polarity}
 m_{C^\circ}=-m_C,
 \qquad
 m_{-C^\circ}=m_C.
\end{equation}
The next theorem shows that circular cones maximize the norm of
the mean metric projection at prescribed statistical dimension.

\begin{theorem}[Mean metric projections at prescribed statistical dimension]
\label{thm:mean-projection-fixed-statdim}
Let $d\geq2$, and let $C\subseteq\R^d$ be a closed convex cone
other than $\{0\}$ and $\R^d$. Put $\delta=\delta(C)$. Then
\begin{equation}\label{eq:mean-projection-fixed-statdim}
 \norm{m_C}\leq\norm{m_{\CC_d(\delta)}},
\end{equation}
with equality if and only if $C$ is circular. Furthermore, the
function
\begin{equation}\label{eq:circular-mean-profile}
 \mathcal M_d(\delta)=\norm{m_{\CC_d(\delta)}},
 \qquad \frac12\leq\delta\leq d-\frac12,
\end{equation}
is continuous and strictly concave, and satisfies
\begin{equation}\label{eq:circular-mean-symmetry-endpoints}
 \mathcal M_d(d-\delta)=\mathcal M_d(\delta),
 \qquad
 \mathcal M_d\left(\frac12\right)
 =\mathcal M_d\left(d-\frac12\right)
 =\frac1{\sqrt{2\pi}}.
\end{equation}
\end{theorem}
The proof of Theorem~\ref{thm:mean-projection-fixed-statdim}
is given in Section~\ref{sec:mean-metric-projections}.
It is interesting to compare the inequalities of
Corollary~\ref{cor:width-projection-variance} and
Theorem~\ref{thm:mean-projection-fixed-statdim}:
\begin{equation}\label{eq:mean-norm-norm-mean-extrema}
  \E\norm{\Pi_C(g)}
  \geq\E\norm{\Pi_{\CC_d(\delta)}(g)},
  \qquad
  \norm{\E\Pi_C(g)}
  \leq\norm{\E\Pi_{\CC_d(\delta)}(g)}.
\end{equation}
Thus, at prescribed statistical dimension, circular cones minimize
the mean of the metric projection norm and maximize the norm of
the mean metric projection. Equality in either inequality
characterizes circular cones. Circular cones also minimize the
Jensen deficit $\E\norm{\Pi_C(g)}-\norm{m_C}$ and maximize the
ratio $\norm{m_C}/\E\norm{\Pi_C(g)}$, with the same equality cases.

Strict concavity and symmetry imply that $\mathcal M_d$ attains
its maximum uniquely at $\delta=d/2$. This gives a second
unrestricted extremal property of the Lorentz cone.

\begin{corollary}[Maximization of the norm of the mean metric projection]
\label{cor:lorentz-mean-maximum}
For every closed convex cone $C\subseteq\R^d$, where $d\geq2$,
\begin{equation}\label{eq:lorentz-mean-maximum}
 \norm{m_C}\leq\norm{m_{\Lambda_d}},
\end{equation}
where $\Lambda_d=\Circ_d(\pi/4)$ is the Lorentz cone.
Equality holds if and only if $C$ can be obtained from $\Lambda_d$
by an orthogonal transformation.
\end{corollary}

\begin{proof}
For $C\notin\{\{0\},\R^d\}$,
Theorem~\ref{thm:mean-projection-fixed-statdim} gives
\[
 \norm{m_C}\leq\mathcal M_d(\delta(C))
 \leq\mathcal M_d(d/2)=\norm{m_{\Lambda_d}}.
\]
Equality requires $C$ to be circular and $\delta(C)=d/2$,
which gives the stated characterization. Conversely, every cone
obtained from $\Lambda_d$ by an orthogonal transformation attains
equality. The cones $\{0\}$ and $\R^d$ have zero mean metric
projection and therefore do not attain the maximum.
\end{proof}

The value $\norm{m_{\Lambda_d}}$ admits a simple probabilistic expression.

\begin{proposition}[The maximal norm of the mean metric projection]
\label{prop:lorentz-mean-exact}
For every $d\geq2$, put $M_d=\norm{m_{\Lambda_d}}$. Then
\begin{equation}\label{eq:lorentz-mean-exact}
 M_d=\frac12\E\max\{\abs{T},\norm{G}\},
\end{equation}
where $T$ is a standard Gaussian random variable and $G$ is an
independent standard Gaussian vector in $\R^{d-1}$. In particular,
$M_2=1/\sqrt\pi$, and $M_d$ is strictly increasing with $d$.
\end{proposition}

The asymptotics in
\cite[Proposition~5.42 and Example~5.44]{Kabluchko26CLT}, together
with Corollary~\ref{cor:lorentz-mean-maximum}, yield
\begin{equation}\label{eq:maximal-mean-asymptotic}
 \max_{\substack{C\subseteq\R^d\\ C\text{ a closed convex cone}}}
 \norm{m_C}^2
 =M_d^2=\frac d4-\frac38+o(1),
 \qquad d\to\infty.
\end{equation}

We now turn to the problem of determining the set of all
vectors $m_C$ attainable as $C$ ranges over closed convex
cones in $\R^d$. Recall that $m_C = 0$ if and only if $C$ is a linear subspace. An important observation is that there
is a gap between zero and the smallest positive value of
$\norm{m_C}$. The lower bound in the following proposition
was established in \cite[Remark~5.7]{Kabluchko26CLT};
here we determine its equality cases.

\begin{proposition}[The smallest positive norm of a mean metric projection]
\label{prop:smallest-positive-mean}
If $C\subseteq\R^d$ is a closed convex cone that is not a linear
subspace, then
\begin{equation}\label{eq:smallest-positive-mean}
 \norm{m_C}\geq\frac1{\sqrt{2\pi}}.
\end{equation}
Equality holds if and only if
\begin{equation}\label{eq:smallest-positive-mean-cones}
 C=\R_+e\oplus L,
\end{equation}
where $e$ is a unit vector, $L\subseteq e^\perp$ is a linear
subspace, and $\oplus$ denotes the orthogonal sum. In this case,
$m_C=e/\sqrt{2\pi}$.
\end{proposition}

These results determine all vectors attainable by $m_C$. For a unit vector $e$ we write
\begin{equation}\label{eq:circular-cone-prescribed-axis}
 \Circ_d(\alpha;e)
 =\{x\in\R^d:\ip{x}{e}\geq\norm{x}\cos\alpha\},
 \qquad 0\leq\alpha\leq\pi/2.
\end{equation}
Thus $\Circ_d(\alpha)=\Circ_d(\alpha;e_1)$.

\begin{corollary}[Attainable mean metric projections]
\label{cor:attainable-mean-projections}
For every $d\geq2$,
\begin{equation}\label{eq:attainable-mean-projections}
  \{m_C:C\subseteq\R^d\text{ a closed convex cone}\}
  =\{0\}\cup
   \left\{m\in\R^d:\frac1{\sqrt{2\pi}}\leq\norm{m}\leq M_d\right\}.
\end{equation}
For every nonzero vector $m$ in this set, put $e=m/\norm{m}$.
There is a unique $\alpha\in[0,\pi/4]$ such that
\begin{equation}\label{eq:canonical-circular-mean-realization}
 m_{\Circ_d(\alpha;e)}=m.
\end{equation}
The circular cones with mean vector $m$ are precisely
$\Circ_d(\alpha;e)$ and $\Circ_d(\pi/2-\alpha;e)$. These cones
coincide if and only if $\norm{m}=M_d$.
\end{corollary}

\begin{proof}
The bounds follow from Corollary~\ref{cor:lorentz-mean-maximum}
and Proposition~\ref{prop:smallest-positive-mean}, while linear
subspaces realize the zero vector. By
Theorem~\ref{thm:mean-projection-fixed-statdim}, the function
$\mathcal M_d$ is continuous and strictly increasing on
$[1/2,d/2]$. Since statistical dimension is strictly increasing
with the half-opening angle, the function
$\alpha\mapsto\norm{m_{\Circ_d(\alpha)}}$ is a continuous,
strictly increasing bijection from $[0,\pi/4]$ onto
$[1/\sqrt{2\pi},M_d]$. By \eqref{eq:circular-mean-axis} below,
the mean projection of $\Circ_d(\alpha;e)$ is a positive multiple
of $e$. This proves the existence and uniqueness asserted in
\eqref{eq:canonical-circular-mean-realization}. Finally,
\eqref{eq:mean-projection-polarity} and
$
 -\Circ_d(\alpha;e)^\circ=\Circ_d(\pi/2-\alpha;e)
$
give the complementary aperture. Strict monotonicity on each side
of $\pi/4$ excludes further realizations by circular cones.
\end{proof}

An interesting connection between our results is that
the inequality
$\norm{m_C}\leq\norm{m_{\CC_d(\delta)}}$,  $\delta=\delta(C)$,
can be deduced from the convex-order comparison
$
 \norm{\Pi_C(U)}^2
 \leq_{\mathrm{cx}}
 \norm{\Pi_{\CC_d(\delta)}(U)}^2,
$
which is the case $q=2$ of
Theorem~\ref{thm:projection-length-convex-order}.
The argument in Subsection~\ref{subsec:mean-fixed-statdim-proof}
uses a test function that is strictly convex on $[0,1]$.

\subsection{Organization of the paper}

Section~\ref{sec:projection-length-convex-order} proves
Theorem~\ref{thm:projection-length-convex-order} using
spherical neighborhood isoperimetry.
Section~\ref{sec:intrinsic-volume-convex-order} proves
Theorem~\ref{thm:intrinsic-volume-convex-order}.
This proof relies on the deep spherical Alexandrov--Fenchel
inequalities recently established by Luo, Wei, and
Zhou~\cite{LuoWeiZhou26}.
Section~\ref{sec:circular-variance} proves
Theorem~\ref{thm:circular-variance-monotonicity} and
Proposition~\ref{prop:lorentz-variance-exact}.
Section~\ref{sec:mean-metric-projections} proves
Theorem~\ref{thm:mean-projection-fixed-statdim}
and the extremal properties of mean metric projections.

The spherical Alexandrov--Fenchel inequalities are not
needed in Sections~\ref{sec:projection-length-convex-order},
\ref{sec:circular-variance}, and
\ref{sec:mean-metric-projections}. In particular, an alternative proof of
Corollary~\ref{cor:variance-fixed-statdim}, based on
Theorem~\ref{thm:projection-length-convex-order} with $q=2$,
is given in Subsection~\ref{subsec:metric-projection-lengths}.
Consequently, both the variance bound at prescribed statistical
dimension in Corollary~\ref{cor:variance-fixed-statdim}
and the unrestricted variance bound in
Corollary~\ref{cor:lorentz-variance-maximum}
can be established independently of the spherical
Alexandrov--Fenchel inequalities.

\section{Convex order of metric projection lengths}
\label{sec:projection-length-convex-order}

In this section we prove
Theorem~\ref{thm:projection-length-convex-order}, including the
strict  inequalities and all equality statements.
The main tool is spherical isoperimetry.

\subsection{Metric projections and spherical neighborhoods}
\label{subsec:projection-spherical-neighborhoods}

Let $\sigma$ denote the rotation-invariant probability measure on
the unit sphere $\mathbb S^{d-1}$, and let $U$ have distribution
$\sigma$. We write
\[
 d_{\mathrm{sph}}(u,v)=\arccos\ip{u}{v},
 \qquad u,v\in\mathbb S^{d-1},
\]
for the spherical geodesic distance. For a nonempty closed set
$A\subseteq\mathbb S^{d-1}$, put
\[
 d_{\mathrm{sph}}(u,A)=\min_{v\in A}d_{\mathrm{sph}}(u,v),
 \qquad
 A_r=\{u\in\mathbb S^{d-1}:d_{\mathrm{sph}}(u,A)\leq r\},
 \quad r\geq0.
\]
Thus all spherical neighborhoods in this section are closed. For
a cone $C\subseteq \R^d$, we abbreviate its spherical section by
\[
\widehat C=C\cap\mathbb S^{d-1}.
\]

\begin{lemma}[Metric projections and spherical distance]
\label{lem:projection-spherical-distance}
Let $C\subseteq\R^d$ be a nonzero closed convex cone. For
$u\in\mathbb S^{d-1}$,
\begin{equation}\label{eq:truncated-angular-distance}
 \beta_C(u):=\arccos\norm{\Pi_C(u)}
 =\min\left\{d_{\mathrm{sph}}(u,\widehat C),\frac\pi2\right\}.
\end{equation}
In particular,
\begin{equation}\label{eq:angular-distance-lipschitz}
 \abs{\beta_C(u)-\beta_C(v)}\leq d_{\mathrm{sph}}(u,v),
 \qquad u,v\in\mathbb S^{d-1}.
\end{equation}
For $0\leq r<\pi/2$,
\begin{equation}\label{eq:spherical-neighborhood-projection-tail}
 \PP\{\norm{\Pi_C(U)}\geq\cos r\}
 =\sigma((\widehat C)_r).
\end{equation}
The endpoint atoms of $\norm{\Pi_C(U)}$ satisfy
\begin{equation}\label{eq:spherical-projection-endpoint-atoms}
 \PP\{\norm{\Pi_C(U)}=1\}=\upsilon_d(C),
 \qquad
 \PP\{\norm{\Pi_C(U)}=0\}=\upsilon_0(C).
\end{equation}
\end{lemma}

\begin{proof}
Equation \eqref{eq:projection-support-identity} gives
\[
 \norm{\Pi_C(u)}
 =\max\left\{0,\max_{v\in\widehat C}\ip{u}{v}\right\}
 =\max\{0,\cos d_{\mathrm{sph}}(u,\widehat C)\}.
\]
This proves \eqref{eq:truncated-angular-distance}. The distance to
a nonempty set is $1$-Lipschitz, and truncation at $\pi/2$
preserves this property, proving \eqref{eq:angular-distance-lipschitz}.
For $r<\pi/2$, the event in
\eqref{eq:spherical-neighborhood-projection-tail} is exactly
$\{U\in(\widehat C)_r\}$.
Finally, Moreau's decomposition gives
\[
 \norm{\Pi_C(u)}=1\ \Longleftrightarrow\ u\in C,
 \qquad
 \norm{\Pi_C(u)}=0\ \Longleftrightarrow\ u\in C^\circ.
\]
Taking spherical measures proves
\eqref{eq:spherical-projection-endpoint-atoms}.
\end{proof}

The restriction $r<\pi/2$ in
\eqref{eq:spherical-neighborhood-projection-tail} is essential:
at $r=\pi/2$, its left-hand side is one, whereas
$(\widehat C)_{\pi/2}$ need not be the whole sphere.

\begin{lemma}[Strict monotonicity of projection moments]
\label{lem:strict-projection-moment-monotonicity}
If $K\subsetneq C$ are closed convex cones in $\R^d$, then, for
every $q>0$,
\begin{equation}\label{eq:strict-projection-moment-monotonicity}
 \E\norm{\Pi_K(U)}^q<\E\norm{\Pi_C(U)}^q,
 \qquad
 \E\norm{\Pi_K(g)}^q<\E\norm{\Pi_C(g)}^q.
\end{equation}
\end{lemma}

\begin{proof}
By \eqref{eq:projection-support-identity}, inclusion gives
$\norm{\Pi_K(x)}\leq\norm{\Pi_C(x)}$ for every $x\in\R^d$.
Choose $u\in(C\setminus K)\cap\mathbb S^{d-1}$. Then
$\norm{\Pi_C(u)}=1$, while Moreau's decomposition gives
$\norm{\Pi_K(u)}<1$. Continuity makes the inequality strict on
an open spherical neighborhood of $u$, and hence on a set of
positive spherical measure. This proves the first assertion. The
second follows from the radial identity
\eqref{eq:gaussian-spherical-projection-moments}.
\end{proof}

For circular cones,
\[
 \beta_{\Circ_d(\alpha)}(u)
 =\min\{(d_{\mathrm{sph}}(u,e_1)-\alpha)_+,\pi/2\}.
\]
Dominated convergence and
Lemma~\ref{lem:strict-projection-moment-monotonicity} therefore show
that $\alpha\mapsto\E\norm{\Pi_{\Circ_d(\alpha)}(g)}^q$ is
continuous and strictly increasing on $[0,\pi/2]$. Every closed
convex cone other than $\{0\}$ and $\R^d$ contains a ray and is contained in a
halfspace through the origin. Its projection moment consequently
lies between the moments of these endpoint cones, which shows that
the cone $\CC_d^{(q)}(s)$ is well defined. The same lemma shows that equality
with the lower or upper endpoint moment forces the cone itself
to be a ray or a halfspace, respectively.

\subsection{Single-crossing lemmas}
\label{subsec:projection-single-crossing}

We use the classical spherical isoperimetric inequality in its
neighborhood form; see \cite[Theorem~5.1.6]{Vershynin18}.
Spherical caps of radii zero and $\pi$ are understood to be a
singleton and the whole sphere, respectively.

\begin{proposition}[Spherical isoperimetric inequality]
\label{prop:spherical-isoperimetry}
Let $A\subseteq\mathbb S^{d-1}$ be nonempty and closed, and let
$B\subseteq\mathbb S^{d-1}$ be a spherical cap with
$\sigma(A)=\sigma(B)$. Then
\begin{equation}\label{eq:spherical-isoperimetry}
 \sigma(A_r)\geq\sigma(B_r),\qquad r\geq0.
\end{equation}
\end{proposition}

The formulation with Euclidean neighborhoods in the cited reference
is equivalent to this one because
$\norm{u-v}=2\sin(d_{\mathrm{sph}}(u,v)/2)$.
The following lemma shows that, as the neighborhood radius
increases, the difference between the spherical volumes of
the neighborhoods of a closed set and a spherical cap can
change sign at most once, from negative to positive.
In particular, once the neighborhood of the closed set has
at least as large a volume as that of the cap, this inequality
persists for all larger radii.

\begin{lemma}[Single crossing of spherical neighborhood volumes]
\label{lem:neighborhood-single-crossing}
Let $A\subseteq\mathbb S^{d-1}$ be nonempty and closed, and let
$B\subseteq\mathbb S^{d-1}$ be a spherical cap. If
$\sigma(A_{r_0})\geq\sigma(B_{r_0})$ for some $r_0\geq0$, then
\begin{equation}\label{eq:neighborhood-single-crossing}
 \sigma(A_r)\geq\sigma(B_r),\qquad r\geq r_0.
\end{equation}
If the inequality at $r_0$ is strict, it remains strict for every
$r\geq r_0$ such that $\sigma(B_r)<1$.
\end{lemma}

\begin{proof}
Closed spherical neighborhoods satisfy
\begin{equation}\label{eq:spherical-neighborhood-semigroup}
 (A_r)_h=A_{r+h},\qquad r,h\geq0.
\end{equation}
One inclusion follows from the triangle inequality; the other is
obtained by taking an intermediate point on a minimizing geodesic
from a nearest point of $A$ to a point of $A_{r+h}$.

Choose a spherical cap $F$, concentric with $B$, such that
$\sigma(F)=\sigma(A_{r_0})$. Then $B_{r_0}\subseteq F$, and
Proposition~\ref{prop:spherical-isoperimetry} gives, for $r\geq r_0$,
\[
 \sigma(A_r)
 =\sigma((A_{r_0})_{r-r_0})
 \geq\sigma(F_{r-r_0})
 \geq\sigma((B_{r_0})_{r-r_0})
 =\sigma(B_r).
\]
If the initial inequality is strict, $F$ has larger radius than
$B_{r_0}$. Its subsequent neighborhoods have strictly larger
measure than those of $B_{r_0}$ until the latter fill the sphere.
This proves the assertion on the strict inequality.
\end{proof}

The following elementary lemma shows that a single crossing of tail probabilities, together with equality of means, implies convex order.

\begin{lemma}[Single crossing and convex order]
\label{lem:tail-single-crossing-convex-order}
Let $X,Y$ be integrable random variables with $\E X=\E Y$.
Suppose that, for some $t_0\in\R$,
\[
 \PP\{X\geq t\}-\PP\{Y\geq t\}
 \begin{cases}
  \geq0,&t<t_0,\\
  \leq0,&t>t_0.
 \end{cases}
\]
Then $X\leq_{\mathrm{cx}}Y$.
\end{lemma}

\begin{proof}
Put $\Delta(t)=\PP\{X\geq t\}-\PP\{Y\geq t\}$.
Recall that, for every integrable random variable $Z$ and
every $t\in\R$,
\[
 \E(Z-t)_+=\int_t^\infty\PP\{Z\geq u\}\,\dd u,
 \qquad
 \E Z
 =\int_0^\infty\PP\{Z\geq u\}\,\dd u
 -\int_{-\infty}^0\PP\{Z<u\}\,\dd u.
\]
Applying these identities to $X$ and $Y$, and using
$\E X=\E Y$, we obtain
\[
 \int_{\R}\Delta(t)\,\dd t=0,
 \qquad
 \E(X-t)_+-\E(Y-t)_+
 =\int_t^\infty\Delta(u)\,\dd u.
\]

For $t\geq t_0$, the last integral is nonpositive by the sign
assumption. For $t<t_0$, it equals
$-\int_{-\infty}^t\Delta(u)\,\dd u\leq0$. The
characterization of convex order given in \eqref{eq:convex-order-positive-parts} proves the
claim. Using $\geq$ rather than $>$ in the tails does not change
any of these integrals.
\end{proof}

The following standard observation will be used for the equality
statements.

\begin{lemma}[Equality for strictly convex test functions]
\label{lem:strictly-convex-test-equality}
Let $X,Y$ be nonnegative integrable random variables with
$X\leq_{\mathrm{cx}}Y$. For every convex function
$\varphi:[0,\infty)\to\R$ with finite expectations,
$\E\varphi(X)\leq\E\varphi(Y)$. If $\varphi$ is strictly
convex, equality holds if and only if $X\eqD Y$.
\end{lemma}

\begin{proof}
By the martingale characterization of convex order
\cite[Theorem~3.A.4]{ShakedShanthikumar07}, we may couple the
variables so that $\E[Y\mid X]=X$. Conditional Jensen's
inequality gives
\[
 \varphi(X)\leq\E[\varphi(Y)\mid X].
\]
If $\varphi$ is strictly convex, equality of expectations forces
$Y=X$ almost surely. This argument also covers $X=0$: on that
event, nonnegativity and the conditional-mean identity force
$Y=0$.  The converse follows immediately from equality in law.
\end{proof}

\subsection{Convex order of spherical and Gaussian metric projection lengths}
\label{subsec:spherical-gaussian-convex-order-proof}

We first prove the convex-order assertions of
Theorem~\ref{thm:projection-length-convex-order}. Throughout the
remainder of this section, fix $q>0$ and a closed convex cone
$C\notin\{\{0\},\R^d\}$, and write
\begin{equation}\label{eq:matched-circular-cone-proof}
 s=\E\norm{\Pi_C(g)}^q,
 \qquad C_*:=\CC_d^{(q)}(s).
\end{equation}

\begin{proof}[Proof of the convex-order assertions in Theorem~\ref{thm:projection-length-convex-order}]
We have to prove that, for the circular cone $C_*$ defined
in \eqref{eq:matched-circular-cone-proof},
\[
 \norm{\Pi_C(U)}^q
 \leq_{\mathrm{cx}}\norm{\Pi_{C_*}(U)}^q,
 \qquad
 \norm{\Pi_C(g)}^q
 \leq_{\mathrm{cx}}\norm{\Pi_{C_*}(g)}^q.
\]
We first establish the spherical comparison using the
single-crossing property of neighborhood volumes and then
deduce the Gaussian comparison by radial decomposition.

\smallskip
\noindent
\textit{Proof of the spherical comparison.}
By the definition of the matched circular cone $C_*$, we have $\E\norm{\Pi_C(g)}^q=\E\norm{\Pi_{C_*}(g)}^q=s$.
Write $g=\rho U$, where $\rho=\norm{g}$ is independent of $U$.
Positive homogeneity of metric projections onto cones gives
\begin{equation}\label{eq:matched-spherical-projection-means}
 \E\norm{\Pi_C(U)}^q
 =\frac{s}{\E\rho^q}
 =\E\norm{\Pi_{C_*}(U)}^q.
\end{equation}
For $0<t\leq1$, put $r=\arccos(t^{1/q})$. By
Lemma~\ref{lem:projection-spherical-distance},
\begin{equation}\label{eq:projection-tail-difference}
  \Delta(t)
  :=\PP\{\norm{\Pi_C(U)}^q\geq t\}
     -\PP\{\norm{\Pi_{C_*}(U)}^q\geq t\}
  =\sigma((\widehat C)_r)-\sigma((\widehat{C_*})_r).
\end{equation}
For $t\leq0$ or $t>1$, both tail probabilities agree, so
$\Delta(t)=0$. Since $\widehat{C_*}$ is a spherical cap and $r$
is strictly decreasing in $t$ on $(0,1]$,
Lemma~\ref{lem:neighborhood-single-crossing} shows that
$\Delta(t)$ has at most one change of sign, from nonnegative to
nonpositive as $t$ increases.
Lemma~\ref{lem:tail-single-crossing-convex-order} therefore yields
\begin{equation}\label{eq:spherical-projection-convex-order-proof}
 \norm{\Pi_C(U)}^q
 \leq_{\mathrm{cx}}\norm{\Pi_{C_*}(U)}^q.
\end{equation}

\smallskip
\noindent
\textit{Proof of the Gaussian comparison.} For every $\lambda>0$ and $t\in\R$, Equation~\eqref{eq:spherical-projection-convex-order-proof} implies
\begin{equation}\label{eq:radial-positive-part-comparison}
 \E\bigl(\lambda^q\norm{\Pi_C(U)}^q-t\bigr)_+
 \leq\E\bigl(\lambda^q\norm{\Pi_{C_*}(U)}^q-t\bigr)_+.
\end{equation}
Integrating with respect to the distribution of $\rho$, and using
independence and homogeneity, gives the corresponding positive-part
inequalities for the $q$th powers of the Gaussian projection lengths.
These powers have equal means by the definition of $C_*$. Applying
\eqref{eq:convex-order-positive-parts} once more proves
\begin{equation}\label{eq:gaussian-projection-convex-order-proof}
 \norm{\Pi_C(g)}^q\leq_{\mathrm{cx}}\norm{\Pi_{C_*}(g)}^q.
\end{equation}
\end{proof}

\subsection{Equality cases and strict inequalities}
\label{subsec:projection-rigidity-strictness}

For the equality characterization in Theorem~\ref{thm:projection-length-convex-order}, we use the following
result of Gao, Hug, and Schneider
\cite[Section~2, Corollary containing~(25)]{GaoHugSchneider03},
stated in conic form.

\begin{proposition}[Maximization of the polar solid angle]
\label{prop:polar-solid-angle-maximum}
Let $C\subseteq\R^d$ be a closed convex cone and let
$0<\alpha<\pi/2$. If
$\upsilon_d(C)=\upsilon_d(\Circ_d(\alpha))$, then
\begin{equation}\label{eq:polar-solid-angle-maximum}
 \upsilon_0(C)\leq\upsilon_0(\Circ_d(\alpha)).
\end{equation}
Equality holds if and only if $C$ can be obtained from
$\Circ_d(\alpha)$ by an orthogonal transformation.
\end{proposition}

\begin{proof}[Proof of the remaining assertions of
Theorem~\ref{thm:projection-length-convex-order}]
Recall that $C_*=\CC_d^{(q)}(s)$, where
$s=\E\norm{\Pi_C(g)}^q$.
We now have to show that, if $C$ is not circular, then
\begin{align}
 \E\bigl(\norm{\Pi_C(U)}^q-t\bigr)_+
 &<\E\bigl(\norm{\Pi_{C_*}(U)}^q-t\bigr)_+,
 &&0<t<1,\label{eq:strict1}\\
 \E\bigl(\norm{\Pi_C(g)}^q-t\bigr)_+
 &<\E\bigl(\norm{\Pi_{C_*}(g)}^q-t\bigr)_+,
 &&t>0.\label{eq:strict2}
\end{align}
We must also prove that equality in distribution in either
convex-order comparison is possible only for circular cones.
The same is to be shown for equality of expectations under
strictly convex test functions, provided both expectations
are finite.

We first show that $\norm{\Pi_C(U)}^q\eqD\norm{\Pi_{C_*}(U)}^q$
implies that $C$ can be obtained from $C_*$ by an
orthogonal transformation. Write $C_*=\Circ_d(\alpha)$.
If $\alpha=0$, then $C_*$ is a ray. Since $C$ contains
a ray and all rays have the same $q$th Gaussian projection
moment, the equality
$
 \E\norm{\Pi_C(g)}^q
 =\E\norm{\Pi_{C_*}(g)}^q
$
and Lemma~\ref{lem:strict-projection-moment-monotonicity}
imply that $C$ itself is a ray.
Similarly, if $\alpha=\pi/2$, then $C_*$ is a halfspace through
the origin. Since $C$ is contained in such a halfspace and all
such halfspaces have the same $q$th Gaussian projection moment,
the same lemma implies that $C$ is itself a halfspace.
We may therefore assume $0<\alpha<\pi/2$.

Equality of the projection-length distributions implies equality
of their atoms at zero and one. Since taking a positive power
preserves these atoms,
\eqref{eq:spherical-projection-endpoint-atoms} gives
\[
 \upsilon_d(C)=\upsilon_d(C_*),
 \qquad
 \upsilon_0(C)=\upsilon_0(C_*).
\]
Proposition~\ref{prop:polar-solid-angle-maximum} now implies that
$C$ can be obtained from $C_*$ by an orthogonal transformation.
Conversely, circular cones with the same projection moment have
the same half-opening angle and hence the same spherical and Gaussian
projection-length distributions.

\smallskip
We now prove the strict inequalities \eqref{eq:strict1} and \eqref{eq:strict2} for
noncircular cones. Suppose that $C$ is not circular.
Then $0<\alpha<\pi/2$, and the random variables
$\norm{\Pi_C(U)}^q$ and $\norm{\Pi_{C_*}(U)}^q$
have different distributions, as shown above.
Their means agree by
\eqref{eq:matched-spherical-projection-means}, so the difference
$\Delta$ in \eqref{eq:projection-tail-difference} satisfies
\begin{equation}\label{eq:projection-tail-zero-integral}
 \int_0^1\Delta(t)\,\dd t=0.
\end{equation}
The tails defined with $\geq$ are left-continuous, so distinct
distributions give a nonzero difference on an interval. The zero
integral therefore forces both positive and negative values in
$(0,1)$.

The strict assertion of
Lemma~\ref{lem:neighborhood-single-crossing} shows that
$\Delta(t_0)>0$ implies $\Delta(t)>0$ for every $0<t<t_0$.
Indeed, for $r<\pi/2$ the comparison cap
$(\widehat{C_*})_r$ has radius $\alpha+r<\pi$ and has not filled
the sphere. The weak assertion of the same lemma, applied by
contraposition, shows that $\Delta(t_0)<0$ implies
$\Delta(t)<0$ for every $t_0<t\leq1$. Thus $\Delta$ is strictly
positive on some interval adjoining zero and strictly negative on
some interval adjoining one.

Choose a crossing threshold $t_*$ so that $\Delta\geq0$ below
$t_*$ and $\Delta\leq0$ above $t_*$. If $0<t\leq t_*$, then
\[
 \int_t^1\Delta(u)\,\dd u
 =-\int_0^t\Delta(u)\,\dd u<0.
\]
If $t_*<t<1$, the integral on the left is again strictly
negative, because its integrand is nonpositive and is strictly
negative near one. Consequently,
\begin{equation}\label{eq:spherical-positive-part-strictness-proof}
  \E\bigl(\norm{\Pi_C(U)}^q-t\bigr)_+
   -\E\bigl(\norm{\Pi_{C_*}(U)}^q-t\bigr)_+
  =\int_t^1\Delta(u)\,\dd u<0,
  \qquad 0<t<1.
\end{equation}

For a fixed $t>0$, the inequality
\eqref{eq:radial-positive-part-comparison} is strict whenever
$\lambda^q>t$: divide by $\lambda^q$ and apply
\eqref{eq:spherical-positive-part-strictness-proof} at the threshold
$t/\lambda^q\in(0,1)$. Since $\PP\{\rho^q>t\}>0$, integration over
the Gaussian radius gives
\begin{equation}\label{eq:gaussian-positive-part-strictness-proof}
 \E\bigl(\norm{\Pi_C(g)}^q-t\bigr)_+
 <\E\bigl(\norm{\Pi_{C_*}(g)}^q-t\bigr)_+,
 \qquad t>0.
\end{equation}
In particular, the Gaussian projection-length distributions cannot
agree when $C$ is not circular. This proves the equality-in-law
characterization for both comparisons. Finally,
Lemma~\ref{lem:strictly-convex-test-equality} proves the assertions
for strictly convex test functions with finite expectations.
\end{proof}

\section{Convex order of conic intrinsic volumes}
\label{sec:intrinsic-volume-convex-order}

In this section we prove
Theorem~\ref{thm:intrinsic-volume-convex-order}. The main geometric
ingredient is an Alexandrov--Fenchel comparison of Grassmann
angles. It yields a majorization theorem for the vector of
Grassmann angles at a prescribed statistical dimension. We start by defining Grassmann angles. Throughout this section,
$d\geq2$.

\subsection{Grassmann angles and the conic Crofton formula}
\label{subsec:grassmann-crofton}

For a closed convex cone $C\subseteq\R^d$, define its
\emph{Grassmann angles} by
\begin{equation}\label{eq:grassmann-angle-definition}
 \gamma_j(C)=\PP\{C\cap L_{d-j}\neq\{0\}\},
 \qquad j=0,\ldots,d,
\end{equation}
where $L_{d-j}$ is a uniformly distributed linear subspace of $\R^d$ of
dimension $d-j$. If $C\neq\{0\}$, then
\begin{equation}\label{eq:grassmann-angle-monotonicity}
 1=\gamma_0(C)\geq\gamma_1(C)\geq\cdots
 \geq\gamma_{d-1}(C)\geq\gamma_d(C)=0.
\end{equation}
Indeed, the subspaces can be coupled as members of a uniformly
distributed complete flag, and the intersection events are then
nested.

If $C$ is not a linear subspace, the conic Crofton formula gives
\begin{equation}\label{eq:conic-crofton-grassmann}
 \gamma_j(C)=2\sum_{r\geq0}\upsilon_{j+1+2r}(C),
 \qquad j=0,\ldots,d;
\end{equation}
see \cite[Fact~5.10]{ALMT14}. As usual, conic intrinsic volumes with
indices outside $\{0,\ldots,d\}$ are zero. Adding two adjacent
identities in \eqref{eq:conic-crofton-grassmann} yields
\begin{equation}\label{eq:intrinsic-tails-grassmann}
 \PP\{V_C\geq j\}
 =\frac{\gamma_{j-1}(C)+\gamma_j(C)}2,
 \qquad j=1,\ldots,d.
\end{equation}
Summing over $j$ gives
\begin{equation}\label{eq:statdim-grassmann}
 \delta(C)=\frac12+\sum_{j=1}^{d-1}\gamma_j(C).
\end{equation}
We will also use the endpoint identities
\begin{equation}\label{eq:grassmann-endpoint-identities}
 \gamma_1(C)=1-2\upsilon_0(C),
 \qquad
 \gamma_{d-1}(C)=2\upsilon_d(C),
\end{equation}
and the polarity relation
\begin{equation}\label{eq:grassmann-polarity}
 \gamma_j(C^\circ)=1-\gamma_{d-j}(C),
 \qquad j=0,\ldots,d.
\end{equation}
The first identity in
\eqref{eq:grassmann-endpoint-identities} follows from the conic
Gauss--Bonnet formula \eqref{eq:gauss-bonnet}. The same formula, together with
$\upsilon_k(C^\circ)=\upsilon_{d-k}(C)$, proves
\eqref{eq:grassmann-polarity}. All formulas from
\eqref{eq:conic-crofton-grassmann} to
\eqref{eq:grassmann-polarity} are used only for cones that are not
linear subspaces.

\subsection{Grassmann angles of circular cones}
\label{subsec:circular-grassmann-angles}

The Grassmann angles of circular cones have a particularly simple
form. For $a,b>0$ and $0\leq z\leq1$, let
\[
 I_z(a,b)=
 \frac{\displaystyle\int_0^z t^{a-1}(1-t)^{b-1}\,\dd t}
      {\displaystyle\int_0^1 t^{a-1}(1-t)^{b-1}\,\dd t}
\]
denote the regularized incomplete beta function.

\begin{lemma}[Grassmann angles of circular cones]
\label{lem:circular-grassmann-angles}
For $1\leq j\leq d-1$ and $0\leq\alpha\leq\pi/2$,
\begin{equation}\label{eq:circular-grassmann-beta}
 \gamma_j(\Circ_d(\alpha))
 =I_{\sin^2\alpha}\left(\frac j2,\frac{d-j}2\right).
\end{equation}
In particular, each function
$\alpha\mapsto\gamma_j(\Circ_d(\alpha))$ is continuous and
strictly increasing from zero to one on $[0,\pi/2]$.
\end{lemma}

\begin{proof}
Let $\Pi_L$ denote orthogonal projection onto a linear subspace
$L$ of dimension $d-j$. Since
\[
 \max_{u\in L\cap\mathbb S^{d-1}}\ip{u}{e_1}
 =\norm{\Pi_Le_1},
\]
we have
\[
 L\cap\Circ_d(\alpha)\neq\{0\}
 \quad\Longleftrightarrow\quad
 \norm{\Pi_Le_1}\geq\cos\alpha
 \quad\Longleftrightarrow\quad
 \norm{\Pi_{L^\perp}e_1}^2\leq\sin^2\alpha.
\]
For uniformly distributed $L$, rotational invariance gives
\[
 \norm{\Pi_{L^\perp}e_1}^2
 \eqD\frac{g_1^2+\cdots+g_j^2}{g_1^2+\cdots+g_d^2},
\]
where $g_1,\ldots,g_d$ are independent standard normal random
variables. This ratio has the beta distribution with parameters
$j/2$ and $(d-j)/2$, proving
\eqref{eq:circular-grassmann-beta}. The remaining assertions
follow from positivity of its density on $(0,1)$.
\end{proof}

\subsection{An Alexandrov--Fenchel comparison of Grassmann angles}
\label{subsec:grassmann-alexandrov-fenchel}
For a cone $C$ that is not a linear subspace, let
$\alpha_1,\ldots,\alpha_{d-1}\in[0,\pi/2]$ be the uniquely
determined angles satisfying
\begin{equation}\label{eq:grassmann-matching-angles}
 \gamma_j(C)=\gamma_j(\Circ_d(\alpha_j)),
 \qquad j=1,\ldots,d-1.
\end{equation}
Their existence follows from the last statement of Lemma~\ref{lem:circular-grassmann-angles}.
\begin{proposition}[Comparison of matching half-opening angles]
\label{prop:grassmann-matching-angle-order}
Let $C\subseteq\R^d$ be a closed convex cone that is not a
linear subspace. The angles defined by
\eqref{eq:grassmann-matching-angles} satisfy
\begin{equation}\label{eq:grassmann-matching-angle-order}
 \alpha_1\geq\alpha_2\geq\cdots\geq\alpha_{d-1}.
\end{equation}
\end{proposition}

\begin{proof}
Suppose first that $d\geq4$ and that
$\widehat C=C\cap\mathbb S^{d-1}$ is a smooth spherically convex body
contained in an open hemisphere. Put $n=d-2$, so that
$\widehat C\subseteq\mathbb S^{n+1}$ and its boundary has
dimension $n$.

We use the spherical Alexandrov--Fenchel inequalities of
Luo, Wei, and Zhou~\cite[Theorem~1.1]{LuoWeiZhou26}.
Let $Q\subseteq\mathbb S^{n+1}$ be a smooth spherically convex
body with nonempty interior, and assume that $Q$ is contained in
an open hemisphere. In the normalization of Luo, Wei, and Zhou,
the spherical quermassintegrals of $Q$ are defined by
\begin{equation}\label{eq:spherical-quermass-normalization}
 \begin{aligned}
  \mathcal A_{-1}(Q)&=\operatorname{Vol}(Q),
  &\mathcal A_0(Q)&=\abs{\partial Q},\\
  \mathcal A_1(Q)&=\int_{\partial Q}\sigma_1\,\dd\mu
                        +n\mathcal A_{-1}(Q),\\
  \mathcal A_r(Q)&=\int_{\partial Q}\sigma_r\,\dd\mu
       +\frac{n-r+1}{r-1}\mathcal A_{r-2}(Q),
  &2&\leq r\leq n-1,
 \end{aligned}
\end{equation}
where $\sigma_r$ is the $r$th elementary symmetric function of
the principal curvatures of $\partial Q$ with respect to the
outward unit normal, and $\dd\mu$ is its area element.
For a spherical ball $B_\rho$ of radius
$0<\rho<\pi/2$, set $f_r(\rho)=\mathcal A_r(B_\rho)$.
The cited theorem states that
\begin{equation}\label{eq:spherical-alexandrov-fenchel}
 \mathcal A_k(Q)
 \geq f_k\circ f_\ell^{-1}(\mathcal A_\ell(Q)),
 \qquad -1\leq\ell<k\leq n-1.
\end{equation}
Its hypotheses allow nonnegative principal curvatures; strict
convexity of the boundary is not required.

\smallskip
To relate this normalization to Grassmann angles, we use the
quermassintegrals $W_r$ of Solanes~\cite{Solanes06} in the notation
of Makowski and Scheuer~\cite[Definition~7.1]{MakowskiScheuer16}.
For $1\leq r\leq n$, $W_r(Q)$ is proportional to the integral
of the Euler characteristic $\chi(Q\cap E_r)$ over totally
geodesic $r$-spheres $E_r$, with a positive proportionality
constant depending only on $n$ and $r$. Since $Q$ is convex
and contained in an open hemisphere, every nonempty
intersection is contractible. For $1\leq j\leq d-2$, the great sphere
$E_{d-j-1}=L_{d-j}\cap\mathbb S^{d-1}$ meets $\widehat C$ precisely
when $L_{d-j}$ meets $C$ in a nonzero vector. Consequently,
\begin{equation}\label{eq:solanes-grassmann}
 W_{d-j-1}(\widehat C)=c_{d,j}\gamma_j(C),
 \qquad c_{d,j}>0,\quad 1\leq j\leq d-1.
\end{equation}
For $j=d-1$, this uses $W_0(Q)=\operatorname{Vol}(Q)$ and
$\gamma_{d-1}(C)=2\upsilon_d(C)$.

Write
$M_r(\partial Q)=\binom nr^{-1}\int_{\partial Q}\sigma_r\,\dd\mu$.
On the unit sphere $\mathbb S^{n+1}$, the recurrence of
Solanes~\cite[Proposition~7 and Corollary~8]{Solanes06} reads
\[
 W_{r+1}(Q)=\frac{M_r(\partial Q)}{n+1}
             +\frac{r}{n-r+2}W_{r-1}(Q),\qquad 1\leq r\leq n-1,
\]
with $W_1(Q)=\abs{\partial Q}/(n+1)$. For this precise normalization,
see \cite[Lemma~7.2]{MakowskiScheuer16}. Multiplying the recurrence
by $(n+1)\binom nr$ gives the term $nW_0(Q)$ for $r=1$.
For $2\leq r\leq n-1$, we use
\[
 \frac{\binom nr}{\binom n{r-2}}\frac{r}{n-r+2}
 =\frac{n-r+1}{r-1}.
\]
Comparison with \eqref{eq:spherical-quermass-normalization}
now gives, by induction,
\begin{equation}\label{eq:quermass-normalization-conversion}
 \mathcal A_{-1}(Q)=W_0(Q),
 \qquad
 \mathcal A_r(Q)=(n+1)\binom nr W_{r+1}(Q),
 \quad 0\leq r\leq n-1.
\end{equation}
Combining \eqref{eq:solanes-grassmann} and
\eqref{eq:quermass-normalization-conversion}, we obtain constants
$a_{d,j}>0$, independent of $C$, such that
\begin{equation}\label{eq:quermass-grassmann}
 \mathcal A_{d-j-2}(\widehat C)=a_{d,j}\gamma_j(C),
 \qquad 1\leq j\leq d-1.
\end{equation}

By \eqref{eq:quermass-grassmann} and
Lemma~\ref{lem:circular-grassmann-angles}, each $f_r$ is strictly
increasing for $-1\leq r\leq n-1$. Moreover, $\widehat C$ contains
a spherical cap of positive radius and, by compactness, is contained
in a cap of radius less than $\pi/2$. Since Grassmann angles are
orthogonally invariant and monotone under inclusion, comparison with
these two caps gives $0<\gamma_j(C)<1$ and hence $0<\alpha_j<\pi/2$
for every $1\leq j\leq d-1$.

Fix $1\leq i<j\leq d-1$. Apply
\eqref{eq:spherical-alexandrov-fenchel} with
$\ell=d-j-2$ and $k=d-i-2$. By
\eqref{eq:grassmann-matching-angles} and
\eqref{eq:quermass-grassmann},
$\mathcal A_\ell(\widehat C)=f_\ell(\alpha_j)$.
Thus $\mathcal A_k(\widehat C)\geq f_k(\alpha_j)$, and
\eqref{eq:quermass-grassmann} gives
\[
 \gamma_i(C)\geq\gamma_i(\Circ_d(\alpha_j)).
\]
The strict monotonicity in
Lemma~\ref{lem:circular-grassmann-angles} now gives
$\alpha_i\geq\alpha_j$.

\smallskip
We next remove the smoothness and hemisphere assumptions. Since
$C$ is not a linear subspace, there is $y\in C$ with $-y\notin C$.
Separation provides a unit vector $h$ such that
\[
 \ip{h}{x}\geq0\quad(x\in C),
 \qquad \ip{h}{y}>0.
\]
For sufficiently small $\varepsilon>0$, set
\[
 C_\varepsilon
 =C\cap\{x\in\R^d:\ip{h}{x}\geq\varepsilon\norm{x}\}.
\]
Its spherical section is nonempty and compactly contained in the
open hemisphere $\{u:\ip{h}{u}>0\}$. These sections converge
to $\widehat C$ in the Hausdorff metric as
$\varepsilon\downarrow0$. Indeed, for each $u\in\widehat C$,
the vectors $(u+t y)/\norm{u+t y}$ belong to $\widehat C$, have
positive inner product with $h$, and tend to $u$ as
$t\downarrow0$; compactness and the nesting of the sections give
Hausdorff convergence.

The gnomonic map $u\mapsto u/\ip{h}{u}$ sends each
$\widehat{C_\varepsilon}$ to a compact convex set in the affine
hyperplane $\{x:\ip{h}{x}=1\}$. Approximate this set by smooth
convex bodies with nonempty interior and apply the inverse
gnomonic map. A diagonal choice gives smooth spherical convex
bodies in open hemispheres converging to $\widehat C$.
Taking all radial multiples with factors in $[0,1]$ gives Hausdorff
convergence of the corresponding intersections with $\mathbb B^d$.
Thus the conic intrinsic volumes converge by
\cite[Proposition~8.2]{MT14}. Since the limiting cone is not a
linear subspace, \eqref{eq:conic-crofton-grassmann} gives
convergence of all its Grassmann angles. The inverse functions
in Lemma~\ref{lem:circular-grassmann-angles} are continuous on
$[0,1]$, so \eqref{eq:grassmann-matching-angle-order} passes to
the limit.

\smallskip
Finally, for $d=3$, only $\alpha_1\geq\alpha_2$ needs to be proved.
If $0<\alpha_2<\pi/2$, the equality
$\gamma_2(C)=\gamma_2(\Circ_3(\alpha_2))$ matches the solid
angles of the two cones. Proposition~\ref{prop:polar-solid-angle-maximum}
and \eqref{eq:grassmann-endpoint-identities} imply
\[
 \gamma_1(C)=1-2\upsilon_0(C)
 \geq1-2\upsilon_0(\Circ_3(\alpha_2))
 =\gamma_1(\Circ_3(\alpha_2)).
\]
Thus $\alpha_1\geq\alpha_2$. If $\alpha_2=0$, the assertion
is immediate. If $\alpha_2=\pi/2$, then
$\gamma_2(C)=1$, so \eqref{eq:grassmann-angle-monotonicity}
gives $\gamma_1(C)=1$ and $\alpha_1=\pi/2$.
For $d=2$, there is only one matching angle and the assertion is
vacuous.
\end{proof}

\begin{remark}\label{rem:gao-hug-schneider}
Let $K=\widehat C\subseteq\mathbb S^{d-1}$ be a spherical convex body
contained in an open hemisphere, and let $B$ be a spherical cap with
$\sigma(B)=\sigma(K)$. Gao, Hug, and Schneider~\cite[p.~166]{GaoHugSchneider03}
conjectured that $U_j(K)\geq U_j(B)$ for $1\leq j\leq d-2$ and proved
the case $j=1$. By their definition~\cite[(17)]{GaoHugSchneider03},
$2U_j(K)=\gamma_j(C)$. In view of \eqref{eq:quermass-grassmann},
the smooth case is precisely \eqref{eq:spherical-alexandrov-fenchel}
with $\ell=-1$ and $k=d-j-2$. This case was already proved in
\cite[Proposition~4.4]{ChenGuanLiScheuer22} and
\cite[Proposition~3.3]{ChenSun22}.

For arbitrary $K$ as above, \eqref{eq:grassmann-endpoint-identities}
shows that $B$ has radius $\alpha_{d-1}$. By
Lemma~\ref{lem:circular-grassmann-angles}, the conjectured inequality
is therefore equivalent to $\alpha_j\geq\alpha_{d-1}$, which follows
from Proposition~\ref{prop:grassmann-matching-angle-order}.
If $\sigma(K)>0$, equality for any such $j$ forces
$\alpha_{d-2}=\alpha_{d-1}$. Since $U_{d-2}$ is proportional to
surface area~\cite[p.~165]{GaoHugSchneider03}, the equality case of
the spherical isoperimetric inequality implies that $K$ is a cap.
\end{remark}

\subsection{Majorization of Grassmann angles at prescribed statistical dimension}
\label{subsec:grassmann-majorization}
For vectors $a,b\in\R^m$ whose coordinates are arranged
in nonincreasing order, we write $a\prec b$ if
\[
 \sum_{j=1}^k a_j\leq\sum_{j=1}^k b_j
 \quad(1\leq k<m),
 \qquad
 \sum_{j=1}^m a_j=\sum_{j=1}^m b_j.
\]
This is the usual majorization order; see
\cite[Chapter~1]{MarshallOlkinArnold11}. In view of
\eqref{eq:grassmann-angle-monotonicity}, the Grassmann-angle
vectors are already arranged in nonincreasing order.

\begin{theorem}[Majorization at prescribed statistical dimension]
\label{thm:grassmann-majorization}
Let $C\subseteq\R^d$ be a closed convex cone that is not a
linear subspace, put $\delta=\delta(C)$, and set
$C_*:=\CC_d(\delta)$. Then
\begin{equation}\label{eq:grassmann-majorization}
 \bigl(\gamma_j(C_*)\bigr)_{j=1}^{d-1}
 \prec
 \bigl(\gamma_j(C)\bigr)_{j=1}^{d-1}.
\end{equation}
The two vectors agree if and only if $C$ can be obtained from
$C_*$ by an orthogonal transformation. If $C$ is not circular,
every proper partial-sum inequality is strict:
\begin{equation}\label{eq:grassmann-strict-partial-sums}
 \sum_{j=1}^k\gamma_j(C_*)
 <\sum_{j=1}^k\gamma_j(C),
 \qquad 1\leq k\leq d-2.
\end{equation}
\end{theorem}

\begin{proof}
Write $C_*=\Circ_d(\alpha)$ and define
\begin{equation}\label{eq:grassmann-differences-partial-sums}
 \Delta_j=\gamma_j(C)-\gamma_j(C_*),
 \qquad
 P_k=\sum_{j=1}^k\Delta_j,
 \qquad P_0=0.
\end{equation}
By \eqref{eq:statdim-grassmann}, $P_{d-1}=0$. By the definition of the angles $\alpha_j$ in
\eqref{eq:grassmann-matching-angles}, we have
\[
 \Delta_j
 =\gamma_j(\Circ_d(\alpha_j))
  -\gamma_j(\Circ_d(\alpha)).
\]
Since the function
$\beta\mapsto\gamma_j(\Circ_d(\beta))$ is strictly increasing by Lemma~\ref{lem:circular-grassmann-angles},
$\Delta_j$ has the same sign as $\alpha_j-\alpha$.
Moreover, by Proposition~\ref{prop:grassmann-matching-angle-order},
$
 \alpha_1\geq\alpha_2\geq\ldots\geq\alpha_{d-1}.
$
Fix $k\in\{1,\ldots,d-1\}$. If $\alpha_k\geq\alpha$,
then $\alpha_j\geq\alpha$ and hence $\Delta_j\geq0$
for all $j\leq k$. Consequently, $P_k\geq0$.
If $\alpha_k<\alpha$, then $\alpha_j<\alpha$ and hence
$\Delta_j<0$ for all $j>k$. Since
$\sum_{j=1}^{d-1}\Delta_j=0$, we obtain
\[
 P_k=-\sum_{j=k+1}^{d-1}\Delta_j\geq0.
\]
Thus $P_k\geq0$ for all $k$, proving
\eqref{eq:grassmann-majorization}.

Suppose that all $\Delta_j$ vanish. If $0<\alpha<\pi/2$,
\eqref{eq:grassmann-endpoint-identities} gives equality of both
$\upsilon_d$ and $\upsilon_0$ for $C$ and $C_*$. The equality
statement in Proposition~\ref{prop:polar-solid-angle-maximum}
then implies that $C$ can be obtained from $C_*$ by an
orthogonal transformation. If $\alpha=0$ or $\alpha=\pi/2$,
the common statistical dimension is that of a ray or a halfspace,
respectively. The endpoint conclusion following
Lemma~\ref{lem:strict-projection-moment-monotonicity} gives the
same assertion. The converse follows from orthogonal invariance.

If $C$ is not circular, the sequence $(\Delta_j)$ is therefore
nonzero. Its zero sum and ordered signs imply
$\Delta_1>0$ and $\Delta_{d-1}<0$. Before the change of sign,
every nonempty partial sum contains $\Delta_1>0$; after it,
every proper partial sum is the negative of a tail containing
$\Delta_{d-1}<0$. Hence $P_k>0$ for $1\leq k\leq d-2$,
which proves \eqref{eq:grassmann-strict-partial-sums}.
\end{proof}

\begin{corollary}[Convex functionals of Grassmann angles]
\label{cor:grassmann-convex-functionals}
Under the assumptions of Theorem~\ref{thm:grassmann-majorization},
for every convex function $\psi:[0,1]\to\R$,
\begin{equation}\label{eq:grassmann-convex-functionals}
 \sum_{j=1}^{d-1}\psi(\gamma_j(C_*))
 \leq\sum_{j=1}^{d-1}\psi(\gamma_j(C)).
\end{equation}
If $\psi$ is strictly convex, equality holds if and only if
$C$ is circular.
\end{corollary}

\begin{proof}
The convex-function characterization of majorization
states that $a\prec b$ implies
\[
 \sum_{j=1}^m\psi(a_j)
 \leq\sum_{j=1}^m\psi(b_j)
\]
for every convex function $\psi$ on an interval
containing their coordinates; see
\cite[Chapter~3]{MarshallOlkinArnold11}.
If $\psi$ is strictly convex, equality holds if and
only if $a=b$, since both vectors have their coordinates
arranged in nonincreasing order.
The equality statement in
Theorem~\ref{thm:grassmann-majorization}
then completes the proof.
\end{proof}

\begin{remark}
The two solid-angle inequalities of
Corollary~\ref{cor:solid-angles-fixed-statdim} can also be deduced
from Theorem~\ref{thm:grassmann-majorization}.
Put $C_*=\CC_d(\delta(C))$. If $C$ is a nonzero proper linear
subspace, then $\upsilon_0(C)=\upsilon_d(C)=0$, whereas both
solid angles of $C_*$ are positive because its half-opening
angle lies in $(0,\pi/2)$. We may therefore assume that $C$ is
not a linear subspace. The partial-sum inequalities and the
equality of the total sums imply
\[
 \gamma_1(C_*)\leq\gamma_1(C),
 \qquad
 \gamma_{d-1}(C_*)\geq\gamma_{d-1}(C).
\]
Since $\gamma_1(C)=1-2\upsilon_0(C)$ and
$\gamma_{d-1}(C)=2\upsilon_d(C)$, it follows that
\[
 \upsilon_0(C)\leq\upsilon_0(C_*),
 \qquad
 \upsilon_d(C)\leq\upsilon_d(C_*).
\]
\end{remark}

\begin{example}
In contrast to the solid angles, the intermediate Grassmann
angles need not be maximized or minimized by circular cones
at prescribed statistical dimension.
We construct a closed convex cone $C\subseteq\R^4$ such that
$\delta(C)=\delta(C^\circ)=2$ and
$
 \gamma_2(C^\circ)<\gamma_2(\Lambda_4)<\gamma_2(C),
$
where $\Lambda_4$ is the Lorentz cone in $\R^4$ with
statistical dimension two.
Choose
$\alpha\in(0,\pi/2)$ such that
$\sin\alpha-\cos\alpha=1/2$, and set
\[
 C=\Circ_3(\alpha)\times\{0\}\subseteq\R^4.
\]
By the product rule \cite[Corollary~5.1]{MT14},
$V_C\eqD V_{\Circ_3(\alpha)}$, since $V_{\{0\}}=0$ almost surely.
Thus \eqref{eq:conic-crofton-grassmann} and the three-dimensional
circular-cone formulas give
\[
 \delta(C)=\frac32+\sin\alpha-\cos\alpha=2,
 \qquad
 \gamma_2(C)=2\upsilon_3(\Circ_3(\alpha))
            =1-\cos\alpha=\frac{5-\sqrt7}{4}.
\]
Polarity gives $\delta(C^\circ)=2$ and, by
\eqref{eq:grassmann-polarity},
$\gamma_2(C^\circ)=(\sqrt7-1)/4$. On the other hand,
\eqref{eq:circular-grassmann-beta} gives
$\gamma_2(\Lambda_4)=1/2$. Consequently,
\begin{equation}\label{eq:grassmann-no-coordinatewise-extremality}
 \gamma_2(C^\circ)=\frac{\sqrt7-1}{4}
 <\gamma_2(\Lambda_4)=\frac12
 <\gamma_2(C)=\frac{5-\sqrt7}{4}.
\end{equation}
Thus the Lorentz cone $\Lambda_4$ neither maximizes nor minimizes $\gamma_2$ among cones of statistical dimension two.
\end{example}

\subsection{Proof of the intrinsic-volume convex-order theorem}
\label{subsec:intrinsic-volume-convex-order-proof}

\begin{proof}[Proof of Theorem~\ref{thm:intrinsic-volume-convex-order}]
First suppose that $C$ is not a linear subspace. Put
$C_*:=\CC_d(\delta(C))$ and retain the notation
$\Delta_j,P_k$ from
\eqref{eq:grassmann-differences-partial-sums}. For an integer
$1\leq k\leq d-1$, summing the tail identity
\eqref{eq:intrinsic-tails-grassmann} gives
\begin{equation}\label{eq:intrinsic-positive-parts-grassmann}
 \E(V_C-k)_+
 =\sum_{j=k+1}^d\PP\{V_C\geq j\}
 =\frac12\gamma_k(C)+\sum_{j=k+1}^{d-1}\gamma_j(C).
\end{equation}
Subtract the corresponding identity for $C_*$ and use
$P_{d-1}=0$. We obtain
\begin{equation}\label{eq:intrinsic-positive-part-partial-sum-identity}
 \E(V_C-k)_+-\E(V_{C_*}-k)_+
 =\frac12\Delta_k-P_k
 =-\frac12(P_{k-1}+P_k).
\end{equation}
Theorem~\ref{thm:grassmann-majorization} makes the right-hand
side nonpositive. If $C$ is not circular, then $d\geq3$, since
for $d=2$ the equality $P_{d-1}=0$ would force the two Grassmann-angle
vectors to agree. Hence for each $1\leq k\leq d-1$ at least one of
$P_{k-1}$ and $P_k$ is a nonempty proper partial sum and is strictly
positive by \eqref{eq:grassmann-strict-partial-sums}. This gives
strict negativity at every such $k$.

Since both random variables are integer-valued, their
positive-part expectation difference is affine on every interval
$[k,k+1]$. It is zero at $t=0$ by equality of the means, and
zero at $t=d$ because both variables are bounded by $d$.
Interpolation therefore proves
\[
 \E(V_C-t)_+\leq\E(V_{C_*}-t)_+,
 \qquad 0\leq t\leq d,
\]
with strict inequality for every $0<t<d$ if $C$ is not circular.
For $t\leq0$, both expectations equal $\delta(C)-t$; for
$t\geq d$, both are zero. The characterization
\eqref{eq:convex-order-positive-parts} proves the required convex
order for cones that are not linear subspaces.

Now suppose that $C$ is a linear subspace of dimension
$m\in\{1,\ldots,d-1\}$. Then $V_C=m$ almost surely, and
Jensen's inequality gives $V_C\leq_{\mathrm{cx}}V_{C_*}$, where
$C_*:=\CC_d(m)$. Its half-opening angle lies in $(0,\pi/2)$,
so $\upsilon_0(C_*)>0$ and $\upsilon_d(C_*)>0$.
For $0<t\leq m$, equality of the means gives
\[
 \E(V_{C_*}-t)_+-\E(V_C-t)_+
 =\E(t-V_{C_*})_+
 \geq t\upsilon_0(C_*)>0.
\]
For $m\leq t<d$, we have
\[
 \E(V_{C_*}-t)_+-\E(V_C-t)_+
 =\E(V_{C_*}-t)_+
 \geq(d-t)\upsilon_d(C_*)>0.
\]
Thus the strict positive-part inequalities also hold for every
nonzero proper linear subspace.

It remains to verify the equality statement for convex test
functions. Let $\varphi:\R\to\R$ be convex and put
\[
 b_j=\varphi(j+1)-2\varphi(j)+\varphi(j-1)\geq0,
 \qquad j=1,\ldots,d-1.
\]
On the integer grid $k=0,\ldots,d$, the identity
\begin{equation}\label{eq:convex-test-integer-grid}
 \varphi(k)=\varphi(0)
 +k\bigl(\varphi(1)-\varphi(0)\bigr)
 +\sum_{j=1}^{d-1}b_j(k-j)_+
\end{equation}
follows by taking successive differences. If the restriction of
$\varphi$ to this grid is not affine, at least one $b_j$ is
positive. Applying \eqref{eq:convex-test-integer-grid} to $V_C$
and $V_{C_*}$ and taking expectations, we see that the affine
terms cancel because the means agree. The strict positive-part inequalities
then give
\[
 \E\varphi(V_C)<\E\varphi(V_{C_*})
\]
whenever $C$ is not circular. Conversely, if $C$ can be obtained
from $C_*$ by an orthogonal transformation, its intrinsic-volume
distribution agrees with that of $C_*$. This proves all
assertions of the theorem.
\end{proof}

\section{Intrinsic-volume variance of circular cones}
\label{sec:circular-variance}

In this section we prove
Theorem~\ref{thm:circular-variance-monotonicity} and
Proposition~\ref{prop:lorentz-variance-exact}.

\subsection{Differentiation identities for circular cones}
\label{subsec:circular-differentiation}

For $0\leq\alpha\leq\pi/2$, write
\[
 q_k(\alpha)=\upsilon_k(\Circ_d(\alpha)),
 \qquad k=0,\ldots,d.
\]
Define the coefficients
\begin{equation}\label{eq:circular-variance-coefficients}
 b_0=b_d=0,
 \qquad
 b_k=
 \frac{2\Gamma((k+1)/2)\Gamma((d-k+1)/2)}
 {\Gamma(k/2)\Gamma((d-k)/2)},
 \quad 1\leq k\leq d-1.
\end{equation}
These coefficients do not depend on $\alpha$.

\begin{lemma}[Differentiation identities]
\label{lem:circular-differentiation}
For $0<\alpha<\pi/2$ and $1\leq j\leq d-1$,
\begin{equation}\label{eq:circular-grassmann-derivative}
 \frac{\dd}{\dd\alpha}\gamma_j(\Circ_d(\alpha))
 =2b_jq_j(\alpha).
\end{equation}
For every function $f:\{0,\ldots,d\}\to\R$,
\begin{equation}\label{eq:circular-expectation-derivative}
 \frac{\dd}{\dd\alpha}\E f(V_{\Circ_d(\alpha)})
 =\sum_{j=1}^{d-1}b_jq_j(\alpha)
       \bigl(f(j+1)-f(j-1)\bigr).
\end{equation}
In particular, writing $V=V_{\Circ_d(\alpha)}$, we have
\begin{equation}\label{eq:circular-variance-covariance}
  \frac{\dd}{\dd\alpha}\delta(\Circ_d(\alpha))
  =2\E b_V,
  \qquad
  \frac{\dd}{\dd\alpha}\tau^2(\Circ_d(\alpha))
  =4\operatorname{Cov}(V,b_V).
\end{equation}
\end{lemma}

\begin{proof}
Differentiating the beta-distribution formula
\eqref{eq:circular-grassmann-beta} gives
\[
 \frac{\dd}{\dd\alpha}\gamma_j(\Circ_d(\alpha))
 =\frac{2\Gamma(d/2)}{\Gamma(j/2)\Gamma((d-j)/2)}
       \sin^{j-1}\alpha\cos^{d-j-1}\alpha.
\]
Comparison with the explicit formula for $q_j(\alpha)$ in
\eqref{eq:circular-intrinsic-volumes} proves
\eqref{eq:circular-grassmann-derivative}.

For $V=V_{\Circ_d(\alpha)}$, finite summation gives
\[
 \E f(V)
 =f(0)+\sum_{k=1}^d
       \bigl(f(k)-f(k-1)\bigr)\PP\{V\geq k\}.
\]
Substitute the identity
\eqref{eq:intrinsic-tails-grassmann} and differentiate. The Grassmann angles
$\gamma_0(\Circ_d(\alpha))=1$ and
$\gamma_d(\Circ_d(\alpha))=0$
are independent of $\alpha$. For
$1\leq j\leq d-1$, the coefficient of
$\frac{\dd}{\dd\alpha}\gamma_j(\Circ_d(\alpha))$ is
$\tfrac12(f(j+1)-f(j-1))$. Equation
\eqref{eq:circular-grassmann-derivative} therefore gives
\eqref{eq:circular-expectation-derivative}.

For the first two moments, the same tail identity reads
\begin{equation}\label{eq:circular-moments-grassmann}
 \E V=\frac12+\sum_{j=1}^{d-1}\gamma_j(\Circ_d(\alpha)),
 \qquad
 \E V^2=\frac12+2\sum_{j=1}^{d-1}j\gamma_j(\Circ_d(\alpha)).
\end{equation}
Their derivatives are $2\E b_V$ and $4\E(Vb_V)$,
respectively. Differentiating
$\tau^2(\Circ_d(\alpha))=\E V^2-(\E V)^2$ proves
\eqref{eq:circular-variance-covariance}.
\end{proof}

\subsection{Strict monotonicity of the intrinsic-volume variance}
\label{subsec:circular-variance-monotonicity-proof}
Our aim is to prove Theorem~\ref{thm:circular-variance-monotonicity}.
We first record two elementary inequalities needed to determine
the sign of the covariance in
\eqref{eq:circular-variance-covariance}.

\begin{lemma}[Monotonicity of the coefficients]
\label{lem:circular-coefficient-monotonicity}
The coefficients in \eqref{eq:circular-variance-coefficients}
satisfy $b_k=b_{d-k}$. Moreover, for
$k,\ell\in\{0,\ldots,d\}$,
\[
 \abs{k-d/2}<\abs{\ell-d/2}
 \quad\Longrightarrow\quad b_k>b_\ell.
\]
\end{lemma}

\begin{proof}
For $x>0$, set
\[
 h(x)=\frac{\Gamma((x+1)/2)}{\Gamma(x/2)}
 =\sqrt\pi\left(
    \int_0^1 t^{x/2-1}(1-t)^{-1/2}\,\dd t
   \right)^{-1}.
\]
Denote the integral on the right-hand side by $I(x)$.
For $x,y>0$ with $x\neq y$ and $\lambda\in(0,1)$,
H\"older's inequality gives
\[
 I(\lambda x+(1-\lambda)y)
 =\int_0^1
   \bigl(t^{x/2-1}(1-t)^{-1/2}\bigr)^\lambda
   \bigl(t^{y/2-1}(1-t)^{-1/2}\bigr)^{1-\lambda}
   \,\dd t
 < I(x)^\lambda I(y)^{1-\lambda}.
\]
The inequality is strict because the functions
$t^{x/2-1}(1-t)^{-1/2}$ and
$t^{y/2-1}(1-t)^{-1/2}$ are not proportional almost everywhere.
Thus $I$ is strictly log-convex, and hence
$\log h=\frac12\log\pi-\log I$ is strictly concave. The function
\[
 x\longmapsto\log\bigl(2h(x)h(d-x)\bigr),
 \qquad 0<x<d,
\]
is therefore strictly concave and symmetric about $d/2$.
Consequently, $2h(x)h(d-x)$ strictly decreases as
$\abs{x-d/2}$ increases. Since
$b_k=2h(k)h(d-k)>0$ for $1\leq k\leq d-1$, whereas $b_0=b_d=0$, the proof is complete.
\end{proof}

\begin{lemma}[Comparison of the endpoint probabilities]
\label{lem:circular-endpoint-ratio}
For $0<\alpha<\pi/4$,
\begin{equation}\label{eq:circular-endpoint-ratio}
 \frac{q_d(\alpha)}{q_0(\alpha)}
 <(\tan\alpha)^{d-1}.
\end{equation}
\end{lemma}

\begin{proof}
Put
\[
 F(z)=\int_0^z\sin^{d-2}v\,\dd v,
 \qquad 0<z<\pi/2.
\]
The substitution $t=\sin v/\sin z$ gives
\begin{equation}\label{eq:normalized-cap-integral}
 \frac{F(z)}{\sin^{d-1}z}
 =\int_0^1
   \frac{t^{d-2}}{\sqrt{1-t^2\sin^2 z}}\,\dd t.
\end{equation}
The integrand is strictly increasing in $z$ for $0<t<1$,
so the ratio on the left is strictly increasing. The cap-volume
formulas \eqref{eq:circular-solid-angle} and \eqref{eq:circular-polar-solid-angle} give
\[
 \frac{q_d(\alpha)}{q_0(\alpha)}
 =\frac{F(\alpha)}{F(\pi/2-\alpha)}.
\]
Comparing \eqref{eq:normalized-cap-integral} at
$\alpha<\pi/2-\alpha$ proves
\eqref{eq:circular-endpoint-ratio}.
\end{proof}

\begin{proof}[Proof of Theorem~\ref{thm:circular-variance-monotonicity}]
Fix $0<\alpha<\pi/4$, and write
\[
 V=V_{\Circ_d(\alpha)},
 \qquad D=\frac d2,
 \qquad u=\tan\alpha\in(0,1),
 \qquad T=\abs{V-D}.
\]
For $r$ in the support of $T$, put
\[
 a(r)=\E[V\mid T=r],
 \qquad \beta(r)=b_{D-r}=b_{D+r}.
\]
Lemma~\ref{lem:circular-coefficient-monotonicity} shows that
$\beta$ is strictly decreasing on this support. We next show
that $a$ is also strictly decreasing.

For an interior symmetric pair of indices $D-r,D+r$, the
explicit circular-cone intrinsic volumes \eqref{eq:circular-intrinsic-volumes} give
\[
 \frac{q_{D+r}(\alpha)}{q_{D-r}(\alpha)}=u^{2r}.
\]
Consequently, for every $r\leq D-1$ in the support of $T$,
\begin{equation}\label{eq:circular-conditional-mean}
 a(r)=D-r\frac{1-u^{2r}}{1+u^{2r}}.
\end{equation}
This formula also holds for the singleton $r=0$ when $d$ is
even. Since $0<u<1$, the right-hand side of
\eqref{eq:circular-conditional-mean} is strictly decreasing
as a function of $r\geq0$.

It remains to compare the endpoint pair $0,d$ with the
preceding pair. By Lemma~\ref{lem:circular-endpoint-ratio},
\[
 \rho:=\frac{q_d(\alpha)}{q_0(\alpha)}
 <u^{d-1}<u^{d-2}=u^{2(D-1)}.
\]
Thus
\begin{equation}\label{eq:circular-endpoint-conditional-mean}
  a(D)
  =D-D\frac{1-\rho}{1+\rho}
  <D-(D-1)\frac{1-u^{2(D-1)}}{1+u^{2(D-1)}}
   =a(D-1).
\end{equation}
The comparison also applies when $d=2$, in which case $D-1=0$.
Hence $a$ is strictly decreasing on the entire support of $T$.

Since $b_V=\beta(T)$ and $a(T)=\E[V\mid T]$, we have
$
 \E[Vb_V]
 =\E\bigl[\beta(T)\E[V\mid T]\bigr]
 =\E[a(T)\beta(T)].
$
Together with $\E V=\E a(T)$, this yields
\[
 \operatorname{Cov}(V,b_V)
 =\operatorname{Cov}(a(T),\beta(T)).
\]
Let $T'$ be an independent copy of $T$. Then
\[
 2\operatorname{Cov}(a(T),\beta(T))
 =\E\bigl[(a(T)-a(T'))(\beta(T)-\beta(T'))\bigr]>0.
\]
Indeed, both functions are strictly decreasing, and $T$ has at
least two support points of positive probability. The product is
therefore nonnegative and is strictly positive on $\{T\neq T'\}$.
Equation~\eqref{eq:circular-variance-covariance} proves strict
increase of the variance for $0<\alpha<\pi/4$.

Polarity gives $\tau^2(\Circ_d(\alpha))=\tau^2(\Circ_d(\pi/2-\alpha))$,
and hence strict decrease for $\pi/4<\alpha<\pi/2$.
By continuity, both strict monotonicity statements extend to
the respective closed intervals.
\end{proof}

\subsection{The exact variance of the Lorentz cone}
\label{subsec:lorentz-variance-exact-proof}

\begin{proof}[Proof of Proposition~\ref{prop:lorentz-variance-exact}]
Let $U$ be uniformly distributed on $\mathbb S^{d-1}$. Since
$\delta(\Lambda_d)=d/2$, the  identity
\eqref{eq:gaussian-spherical-projection-moments} gives
\[
 \E\norm{\Pi_{\Lambda_d}(U)}^2=\frac12.
\]
Using \eqref{eq:projection-mean-variance}, the same
identity \eqref{eq:gaussian-spherical-projection-moments} with exponent $q=4$, and $\E\norm{g}^4=d(d+2)$,
we obtain
\begin{equation}\label{eq:lorentz-variance-spherical}
  \tau^2(\Lambda_d)
  =\E\norm{\Pi_{\Lambda_d}(g)}^4-\frac{d^2}{4}-d
  =d(d+2)\Var\bigl(\norm{\Pi_{\Lambda_d}(U)}^2\bigr)
    -\frac d2.
\end{equation}
For $u\in\mathbb S^{d-1}$ with $\abs{u_1}\leq1/\sqrt2$,
the projection onto the Lorentz cone satisfies
\[
 \norm{\Pi_{\Lambda_d}(u)}^2
 =\frac12+u_1\sqrt{1-u_1^2}.
\]
Outside this range, the squared projection length is either zero
or one. It follows that, for every $u\in\mathbb S^{d-1}$,
\begin{equation}\label{eq:lorentz-projection-positive-part}
 \left(\norm{\Pi_{\Lambda_d}(u)}^2-\frac12\right)^2
 =u_1^2(1-u_1^2)+\frac14(2u_1^2-1)_+^2.
\end{equation}
The spherical coordinate moments
\[
 \E U_1^2=\frac1d,
 \qquad
 \E U_1^4=\frac{3}{d(d+2)}
\]
therefore imply
\[
 \Var\bigl(\norm{\Pi_{\Lambda_d}(U)}^2\bigr)
 =\frac{d-1}{d(d+2)}+\frac14\E(2U_1^2-1)_+^2.
\]
Substituting in \eqref{eq:lorentz-variance-spherical} yields
the representation
\begin{equation}\label{eq:lorentz-variance-positive-part}
 \tau^2(\Lambda_d)
 =\frac{d-2}{2}
  +\frac{d(d+2)}4\E(2U_1^2-1)_+^2.
\end{equation}
Finally, the angle $\Theta=\arccos U_1$ has density
\[
 c_d\sin^{d-2}\beta,
 \qquad 0\leq\beta\leq\pi,
 \qquad
 c_d=\frac{\Gamma(d/2)}{\sqrt\pi\,\Gamma((d-1)/2)}.
\]
The integrand in \eqref{eq:lorentz-variance-positive-part}
vanishes unless $\Theta<\pi/4$ or $\Theta>3\pi/4$.
Reflection about $\pi/2$ gives
\[
 \E(2U_1^2-1)_+^2
 =2c_d\int_0^{\pi/4}
       \cos^2(2\beta)\sin^{d-2}\beta\,\dd\beta.
\]
Hence
\[
 \tau^2(\Lambda_d)
 =\frac{d-2}{2}
 +\frac{d(d+2)\Gamma(d/2)}
 {2\sqrt\pi\,\Gamma((d-1)/2)}
 \int_0^{\pi/4}
       \cos^2(2\beta)\sin^{d-2}\beta\,\dd\beta,
\]
as asserted.
\end{proof}

\begin{remark}
Representation~\eqref{eq:lorentz-variance-positive-part} also
shows that $\tau^2(\Lambda_d)>(d-2)/2$ for every $d\geq2$,
since the event $\{U_1^2>1/2\}$ has positive
probability.
\end{remark}

\section{Extremal properties of mean metric projections}
\label{sec:mean-metric-projections}
In this section we prove
Theorem~\ref{thm:mean-projection-fixed-statdim} and
Propositions~\ref{prop:lorentz-mean-exact}
and~\ref{prop:smallest-positive-mean}.
We also give an independent proof of
Corollary~\ref{cor:lorentz-mean-maximum}.
Unless stated otherwise, $d\geq2$.

\subsection{Spherical representation of mean metric projections}
\label{subsec:spherical-mean-representation}

Let $\sigma$ be the uniform probability measure on
$\mathbb S^{d-1}$. For $d=1$, it assigns mass $1/2$ to each of
the points $-1$ and $1$. Write $g=\rho U$, where
$\rho=\norm{g}$ and $U$ is uniform on $\mathbb S^{d-1}$,
independently of $\rho$. For a closed convex cone
$C\subseteq\R^d$, put
\[
 H_C(u)=\norm{\Pi_C(u)}^2,\qquad u\in\mathbb S^{d-1}.
\]
The function $H_C$ is continuous and takes values in $[0,1]$.

\begin{lemma}[Spherical representation]
\label{lem:spherical-mean-representation}
For every $d\geq1$ and every closed convex cone $C\subseteq\R^d$,
\begin{equation}\label{eq:spherical-mean-representation}
 \delta(C)=d\int_{\mathbb S^{d-1}}H_C(u)\,\dd\sigma(u),
 \qquad
 m_C=\frac{\E\rho^3}{2}
       \int_{\mathbb S^{d-1}}u\,H_C(u)\,\dd\sigma(u).
\end{equation}
Moreover,
\begin{equation}\label{eq:mean-cone-dual-membership}
 m_C\in C\cap(-C^\circ).
\end{equation}
\end{lemma}

\begin{proof}
By \eqref{eq:projection-mean-variance}, positive homogeneity
of the metric projection, and independence of $\rho$ and $U$,
we have
\[
 \delta(C)
 =\E\norm{\Pi_C(g)}^2
 =\E\bigl[\rho^2\norm{\Pi_C(U)}^2\bigr]
 =\E\rho^2\,\E H_C(U)
 =d\int_{\mathbb S^{d-1}}H_C(u)\,\dd\sigma(u),
\]
where we used $\E\rho^2=d$ in the last step.

The function $f(x):=\norm{\Pi_C(x)}^2$ is continuously
differentiable, with gradient $\nabla f(x)=2\Pi_C(x)$; see
\cite[Section~3.1]{Kabluchko26CLT}.
Gaussian integration by parts gives $\E[g f(g)]=\E[\nabla f(g)]$,
and hence
\[
 \E\bigl[g\norm{\Pi_C(g)}^2\bigr]
 =2\E\Pi_C(g)=2m_C.
\]
The integration by parts is justified by the polynomial
growth of the function and its gradient.
Writing $g=\rho U$ and using positive homogeneity of the
metric projection and independence of $\rho$ and $U$, we obtain
\[
  2m_C
  =\E\bigl[\rho^3 U H_C(U)\bigr]
  =\E\rho^3\,\E[U H_C(U)]
  =\E\rho^3\int_{\mathbb S^{d-1}}
                 u\,H_C(u)\,\dd\sigma(u).
\]
This proves the second identity in
\eqref{eq:spherical-mean-representation}.
Finally, closedness and
convexity give $m_C\in C$, while Moreau's decomposition gives
$-m_C=m_{C^\circ}\in C^\circ$. This proves
\eqref{eq:mean-cone-dual-membership}; see also
\cite[Proposition~5.5]{Kabluchko26CLT}.
\end{proof}

For an orthogonal transformation $Q:\R^d \to \R^d$, the identity
$\Pi_{QC}(x)=Q\Pi_C(Q^{\mathsf T}x)$ gives $m_{QC}=Qm_C$.
Every orthogonal transformation fixing $e$ preserves
$\Circ_d(\alpha;e)$, so its mean projection is parallel to $e$.
By \eqref{eq:mean-cone-dual-membership} and
\eqref{eq:mean-zero-subspace}, this vector is nonzero and belongs
to the cone. Since $-e$ lies outside the cone, we obtain
\begin{equation}\label{eq:circular-mean-axis}
 m_{\Circ_d(\alpha;e)}
 =\norm{m_{\Circ_d(\alpha)}}\,e,
 \qquad \norm{m_{\Circ_d(\alpha)}}>0,
 \quad 0\leq\alpha\leq\pi/2.
\end{equation}

\subsection{Maximizing the norm of the mean projection}
\label{subsec:mean-fixed-statdim-proof}

To prove \eqref{eq:mean-projection-fixed-statdim} in
Theorem~\ref{thm:mean-projection-fixed-statdim}, we first compare
the components of the two mean metric projections along a
prescribed unit vector.

\begin{proposition}[A directional comparison]
\label{prop:directional-mean-comparison}
Let $C\subseteq\R^d$ be a closed convex cone other than
$\{0\}$ and $\R^d$, and let $e\in\mathbb S^{d-1}$.
Choose $\alpha\in[0,\pi/2]$ so that
$\delta(\Circ_d(\alpha))=\delta(C)$, and put
$C_*=\Circ_d(\alpha;e)$. Then
\begin{equation}\label{eq:directional-mean-comparison}
 \ip{m_C}{e}\leq\ip{m_{C_*}}{e}
 =\mathcal M_d(\delta(C)).
\end{equation}
Equality holds if and only if $C=C_*$.
\end{proposition}
\begin{proof}
By the spherical representation of mean metric projections in
\eqref{eq:spherical-mean-representation}, our goal is to prove that
\[
 \int_{\mathbb S^{d-1}}\ip{u}{e}
 \bigl(H_C(u)-H_{C_*}(u)\bigr)\,\dd\sigma(u)
 \leq0.
\]
To deduce this inequality from the convex-order comparison
of $H_C(U)$ and $H_{C_*}(U)$, we seek a differentiable convex function
$\Phi_\alpha:[0,1]\to\R$ such that, for every
$u\in\mathbb S^{d-1}$, the function
\[
 [0,1]\ni t\longmapsto
 \ip{u}{e}t-\Phi_\alpha(t)
\]
attains its maximum at $t=H_{C_*}(u)$.
To construct such a function, fix $u\in\mathbb S^{d-1}$ and put
$\beta=d_{\mathrm{sph}}(u,e)$.
If $0<H_{C_*}(u)<1$, then, by
Lemma~\ref{lem:projection-spherical-distance},
\[
 H_{C_*}(u)=\cos^2(\beta-\alpha),
 \qquad
 \alpha<\beta<\alpha+\pi/2.
\]
Consequently,
\[
 \ip{u}{e}
 =\cos\beta
 =\cos(\beta-\alpha)\cos\alpha
   -\sin(\beta-\alpha)\sin\alpha
 =\sqrt{H_{C_*}(u)}\cos\alpha
   -\sqrt{1-H_{C_*}(u)}\sin\alpha.
\]
Since an interior maximizer of the above function must satisfy
$\Phi_\alpha'(H_{C_*}(u))=\ip{u}{e}$, this suggests defining
\begin{equation}\label{eq:mean-comparison-convex-test}
 \Phi_\alpha(t)
 =\frac23\bigl(t^{3/2}\cos\alpha
              +(1-t)^{3/2}\sin\alpha\bigr),
 \qquad 0\leq t\leq1.
\end{equation}
This function is strictly convex, and its derivative is
\[
 \Phi_\alpha'(t)
 =\sqrt t\,\cos\alpha-\sqrt{1-t}\,\sin\alpha.
\]

Let us verify that the function
$t\mapsto\ip{u}{e}t-\Phi_\alpha(t)$ indeed attains its
unique maximum at $t=H_{C_*}(u)$.
It is strictly concave on $[0,1]$, and if
$0<H_{C_*}(u)<1$, its derivative vanishes at
$t=H_{C_*}(u)$ by the preceding calculation.
If $H_{C_*}(u)=1$, then $\ip{u}{e}\geq\cos\alpha=\Phi_\alpha'(1)$,
so its derivative at $t=1$ is nonnegative, and the maximum
is attained at $t=1$.
Similarly, if $H_{C_*}(u)=0$, then $\ip{u}{e}\leq-\sin\alpha=\Phi_\alpha'(0)$,
so its derivative at $t=0$ is nonpositive, and the maximum
is attained at $t=0$.
In all three cases, strict concavity ensures uniqueness of
the maximizer.

We have thus proved that, for every $u\in\mathbb S^{d-1}$
and every $t\in[0,1]$,
\begin{equation}\label{eq:mean-comparison-supporting-line}
 \ip{u}{e}\bigl(t-H_{C_*}(u)\bigr)
 \leq
 \Phi_\alpha(t)-\Phi_\alpha(H_{C_*}(u)),
\end{equation}
with strict inequality whenever $t\neq H_{C_*}(u)$.

Since $\delta(C)=\delta(C_*)$,
Theorem~\ref{thm:projection-length-convex-order} with $q=2$
gives
\[
 H_C(U)\leq_{\mathrm{cx}}H_{C_*}(U).
\]
Extend $\Phi_\alpha$ affinely beyond $[0,1]$, using its
endpoint derivatives, so that the extension is convex on $\R$.
Substituting $t=H_C(u)$ in
\eqref{eq:mean-comparison-supporting-line}, integrating,
and applying the convex-order comparison, we obtain
\begin{equation}\label{eq:integrated-mean-comparison}
 \int_{\mathbb S^{d-1}}\ip{u}{e}
       \bigl(H_C(u)-H_{C_*}(u)\bigr)\,\dd\sigma(u)
 \leq
 \E\Phi_\alpha(H_C(U))
 -\E\Phi_\alpha(H_{C_*}(U))
 \leq0.
\end{equation}
Together with \eqref{eq:spherical-mean-representation}
and \eqref{eq:circular-mean-axis}, this proves
\eqref{eq:directional-mean-comparison}.

If $\ip{m_C}{e}=\ip{m_{C_*}}{e}$, then the integral on the
left-hand side of \eqref{eq:integrated-mean-comparison}
vanishes, so both inequalities in
\eqref{eq:integrated-mean-comparison} must be equalities.
By the strictness of
\eqref{eq:mean-comparison-supporting-line} whenever
$t\neq H_{C_*}(u)$, it follows that
$H_C(u)=H_{C_*}(u)$ for $\sigma$-almost every
$u\in\mathbb S^{d-1}$.
By continuity, this equality holds for all
$u\in\mathbb S^{d-1}$.
Since $H_C(u)=1$ if and only if $u\in C$, we conclude that
$C\cap\mathbb S^{d-1}=C_*\cap\mathbb S^{d-1}$,
and hence $C=C_*$.
The converse is immediate.
\end{proof}

\begin{proof}[Proof of the inequality $\norm{m_C}\leq\norm{m_{\CC_d(\delta(C))}}$ in
Theorem~\ref{thm:mean-projection-fixed-statdim}]
Taking the supremum over $e\in\mathbb S^{d-1}$ in
\eqref{eq:directional-mean-comparison} yields
\[
 \norm{m_C}\leq\mathcal M_d(\delta(C)).
\]
If equality holds, the right-hand side is positive by
\eqref{eq:circular-mean-axis}. We may therefore take
$e=m_C/\norm{m_C}$ in
Proposition~\ref{prop:directional-mean-comparison}, which shows
that $C=\Circ_d(\alpha;e)$. Conversely, covariance under
orthogonal transformations shows that every circular cone
attains equality.
\end{proof}

\subsection{Strict concavity of the optimal value}
\label{subsec:optimal-mean-concavity}

\begin{proof}[Proof of the remaining assertions in
Theorem~\ref{thm:mean-projection-fixed-statdim}]
For $u\in\mathbb S^{d-1}$, write
$\beta=d_{\mathrm{sph}}(u,e_1)$. The squared projection
length for a circular cone is
\[
 H_{\Circ_d(\alpha)}(u)
 =\cos^2\!\left(\min\{(\beta-\alpha)_+,\pi/2\}\right).
\]
The spherical integration density of $\beta$ is
$c_d\sin^{d-2}\beta$, where
$c_d=\Gamma(d/2)/(\sqrt\pi\,\Gamma((d-1)/2))$.
For $0<\alpha<\pi/2$, differentiating the displayed
profile with respect to $\alpha$ gives
\[
 \frac{\partial}{\partial\alpha}
       H_{\Circ_d(\alpha)}(u)
 =\sin\bigl(2(\beta-\alpha)\bigr)
       \mathbf1_{\{\alpha<\beta<\alpha+\pi/2\}}.
\]
At the two transition points the derivative is zero. Its absolute
value is at most one, so differentiation under the integrals in
\eqref{eq:spherical-mean-representation} is justified. In
particular,
\[
 \frac{\dd}{\dd\alpha}\delta(\Circ_d(\alpha))
 =dc_d\int_\alpha^{\alpha+\pi/2}
       \sin\bigl(2(\beta-\alpha)\bigr)
       \sin^{d-2}\beta\,\dd\beta>0.
\]
Using \eqref{eq:circular-mean-axis} and dividing the derivative
of $\norm{m_{\Circ_d(\alpha)}}$ by that of $\delta(\Circ_d(\alpha))$,
we obtain
\begin{equation}\label{eq:optimal-mean-derivative}
 \mathcal M_d'\bigl(\delta(\Circ_d(\alpha))\bigr)
 =\frac{\E\rho^3}{2d}
  \frac{\displaystyle\int_\alpha^{\alpha+\pi/2}
    \cos\beta\,\sin\bigl(2(\beta-\alpha)\bigr)
       \sin^{d-2}\beta\,\dd\beta}
  {\displaystyle\int_\alpha^{\alpha+\pi/2}
    \sin\bigl(2(\beta-\alpha)\bigr)
       \sin^{d-2}\beta\,\dd\beta}.
\end{equation}

Let $p_\alpha$ denote the probability density on $[0,\pi]$
proportional to
$ \sin\bigl(2(\beta-\alpha)\bigr)\sin^{d-2}\beta \mathbf1_{\{\alpha<\beta<\alpha+\pi/2\}}$.
The ratio of integrals in \eqref{eq:optimal-mean-derivative}
is $\int_0^\pi\cos\beta\,p_\alpha(\beta)\,\dd\beta$.
We show that this quantity is strictly decreasing in $\alpha$.

Fix $0<\alpha_1<\alpha_2<\pi/2$.
On the interval $(\alpha_2,\alpha_1+\pi/2)$, where both
densities are positive, the ratio $p_{\alpha_2}/p_{\alpha_1}$
is a positive constant times
\[
 \frac{\sin\bigl(2(\beta-\alpha_2)\bigr)}
      {\sin\bigl(2(\beta-\alpha_1)\bigr)}.
\]
This function increases strictly from zero to infinity, since
\[
 \frac{\dd}{\dd\beta}
 \frac{\sin\bigl(2(\beta-\alpha_2)\bigr)}
      {\sin\bigl(2(\beta-\alpha_1)\bigr)}
 =\frac{2\sin\bigl(2(\alpha_2-\alpha_1)\bigr)}
       {\sin^2\!\bigl(2(\beta-\alpha_1)\bigr)}>0.
\]
Consequently, there is a unique $b$ in this interval at which
$p_{\alpha_2}-p_{\alpha_1}$ changes sign from negative to
positive. Outside this interval, only $p_{\alpha_1}$ is positive
on $(\alpha_1,\alpha_2]$, and only $p_{\alpha_2}$ is positive on
$[\alpha_1+\pi/2,\alpha_2+\pi/2)$. Since both densities
integrate to one and $\cos\beta$ is strictly decreasing,
\[
  \int_0^\pi\cos\beta
       \bigl(p_{\alpha_2}(\beta)-p_{\alpha_1}(\beta)\bigr)
       \,\dd\beta
  =\int_0^\pi(\cos\beta-\cos b)
       \bigl(p_{\alpha_2}(\beta)-p_{\alpha_1}(\beta)\bigr)
       \,\dd\beta<0.
\]
Because $\delta(\Circ_d(\alpha))$ is strictly increasing,
\eqref{eq:optimal-mean-derivative} shows that
$\mathcal M_d'$ is strictly decreasing on
$(1/2,d-1/2)$. Hence $\mathcal M_d$ is strictly concave
there.

For every fixed $u\in\mathbb S^{d-1}$, the function
$\alpha\mapsto H_{\Circ_d(\alpha)}(u)$ is continuous on
$[0,\pi/2]$ and takes values in $[0,1]$.
By dominated convergence and
\eqref{eq:spherical-mean-representation}, the function
$\alpha\mapsto m_{\Circ_d(\alpha)}$, and hence its norm,
is continuous on $[0,\pi/2]$.
Since $\alpha\mapsto\delta(\Circ_d(\alpha))$ is continuous
and strictly increasing, its inverse is continuous as well.
It follows that $\mathcal M_d$ is continuous on
$[1/2,d-1/2]$.
By continuity, concavity of $\mathcal M_d$ extends to the
closed interval $[1/2,d-1/2]$.
If equality held in the concavity inequality for two distinct
points of this interval and a weight $\lambda\in(0,1)$, then
$\mathcal M_d$ would be affine on the interval between these
points, contradicting its strict concavity on $(1/2,d-1/2)$.
Thus $\mathcal M_d$ is strictly concave on $[1/2,d-1/2]$.

Finally, $-\Circ_d(\alpha;e)^\circ=\Circ_d(\pi/2-\alpha;e)$.
Together with \eqref{eq:mean-projection-polarity} and
$\delta(C^\circ)=d-\delta(C)$, this gives
$\mathcal M_d(d-\delta)=\mathcal M_d(\delta)$.
At $\alpha=0$, projection onto the ray $\R_+e$ has mean
$e/\sqrt{2\pi}$. Polarity gives the same mean for the
halfspace with inward normal $e$. This proves the endpoint
values and completes the proof.
\end{proof}

\subsection{A direct proof of the Lorentz-cone maximum}
\label{subsec:lorentz-mean-direct-proof}

\begin{proof}[Independent proof of
Corollary~\ref{cor:lorentz-mean-maximum}]
The cone $\{0\}$ has $m_C = 0$, so assume that $C\neq\{0\}$.
Fix $e\in\mathbb S^{d-1}$ and put $K=\Circ_d(\pi/4;e)$.
For every $u\in\mathbb S^{d-1}$ with $\ip{u}{e}\geq0$, write
\[
 z=\ip{u}{e},\qquad u'=u-2ze.
\]
Thus $u'$ is the reflection of $u$ across the hyperplane
$e^\perp$. We have
\[
 \ip{u'}{e}=-z,\qquad
 \ip{u}{u'}=1-2z^2,\qquad
 d_{\mathrm{sph}}(u,u')=2\arcsin z.
\]
By \eqref{eq:spherical-mean-representation} and reflection
invariance of $\sigma$, we have
\[
 \ip{m_C}{e}
 =\frac{\E\rho^3}{2}
   \int_{\mathbb S^{d-1}}\ip{u}{e}H_C(u)\,\dd\sigma(u)
 =\frac{\E\rho^3}{2}
   \int_{\{u:\ip{u}{e}\geq0\}}
   z\bigl(H_C(u)-H_C(u')\bigr)\,\dd\sigma(u).
\]
To prove that $\ip{m_C}{e}\leq\ip{m_K}{e}$, it therefore
suffices to establish the pointwise inequality
\[
 H_C(u)-H_C(u')
 \leq H_K(u)-H_K(u')
\]
for every $u\in\mathbb S^{d-1}$ with $\ip{u}{e}\geq0$.

Recall from Lemma~\ref{lem:projection-spherical-distance} that
the function
\[
 \beta_C(u)=\arccos\norm{\Pi_C(u)}
\]
takes values in $[0,\pi/2]$ and is $1$-Lipschitz with respect
to the spherical distance. In particular,
\[
 H_C(u)=\cos^2\beta_C(u),\qquad
 \abs{\beta_C(u')-\beta_C(u)}
 \leq 2\arcsin z.
\]

Suppose first that $0\leq z\leq1/\sqrt2$ and
$\beta_C(u')\geq\beta_C(u)$. Using the trigonometric identity
$\cos^2 a-\cos^2 b=\sin(a+b)\sin(b-a)$, we obtain
\[
 H_C(u)-H_C(u')
 =\sin\bigl(\beta_C(u)+\beta_C(u')\bigr)
   \sin\bigl(\beta_C(u')-\beta_C(u)\bigr)
 \leq\sin(2\arcsin z)=2z\sqrt{1-z^2}.
\]
Here we used the fact that the first sine factor is at most
one, while
\[
 0\leq\beta_C(u')-\beta_C(u)
 \leq2\arcsin z\leq\pi/2.
\]
If $\beta_C(u')<\beta_C(u)$, then
$H_C(u)-H_C(u')<0$, so the same upper bound holds.
For $z\geq1/\sqrt2$, we simply use the fact that
$H_C$ takes values in $[0,1]$.
Altogether, we have proved that
\begin{equation}\label{eq:reflected-projection-bound}
 H_C(u)-H_C(u')
 \leq
 \begin{cases}
  2z\sqrt{1-z^2},&0\leq z\leq1/\sqrt2,\\
  1,&1/\sqrt2\leq z\leq1.
 \end{cases}
\end{equation}

We next show that the Lorentz cone $K$ attains this upper
bound for every $u$ under consideration.
Put $\theta=\arcsin z$. The spherical distances from $u$
and $u'$ to the axis $e$ are
\[
 d_{\mathrm{sph}}(u,e)=\frac{\pi}{2}-\theta,
 \qquad
 d_{\mathrm{sph}}(u',e)=\frac{\pi}{2}+\theta.
\]
Since $\widehat K$ is the spherical cap of radius $\pi/4$
centered at $e$, Lemma~\ref{lem:projection-spherical-distance}
gives, for $0\leq\theta\leq\pi/4$,
\[
 \beta_K(u)=\frac{\pi}{4}-\theta,
 \qquad
 \beta_K(u')=\frac{\pi}{4}+\theta.
\]
Consequently,
\[
 H_K(u)-H_K(u')
 =\cos^2\left(\frac{\pi}{4}-\theta\right)
   -\cos^2\left(\frac{\pi}{4}+\theta\right)
 =\sin(2\theta)=2z\sqrt{1-z^2}.
\]
For $\pi/4\leq\theta\leq\pi/2$, we have
$u\in K$ and $u'\in K^\circ=-K$, and hence
$H_K(u)=1$ and $H_K(u')=0$.
This shows that the right-hand side of
\eqref{eq:reflected-projection-bound} is exactly
$H_K(u)-H_K(u')$.

Multiplying the resulting pointwise inequality by $z$
and integrating, we obtain
\begin{equation}\label{eq:reflected-mean-bound}
 \begin{aligned}
 \ip{m_C}{e}
 &=\frac{\E\rho^3}{2}
   \int_{\{u:\ip{u}{e}\geq0\}}
   z\bigl(H_C(u)-H_C(u')\bigr)\,\dd\sigma(u)\\
 &\leq\frac{\E\rho^3}{2}
   \int_{\{u:\ip{u}{e}\geq0\}}
   z\bigl(H_K(u)-H_K(u')\bigr)\,\dd\sigma(u)
 =\ip{m_K}{e}=M_d.
 \end{aligned}
\end{equation}
Taking the supremum over $e\in\mathbb S^{d-1}$ yields
$\norm{m_C}\leq M_d$.

It remains to establish the equality characterization.
Suppose that $\norm{m_C}=M_d$ and choose
$e=m_C/\norm{m_C}$.
Then equality holds in \eqref{eq:reflected-mean-bound}.
The function
\[
 u\longmapsto
 z\bigl(H_K(u)-H_K(u')-H_C(u)+H_C(u')\bigr)
\]
is nonnegative and continuous on the hemisphere
$\ip{u}{e}\geq0$, and its integral is zero.
It therefore vanishes throughout the hemisphere.
In particular, for every $u\in\mathbb S^{d-1}$ with
$z=\ip{u}{e}>1/\sqrt2$, we have
\[
 H_C(u)-H_C(u')
 =H_K(u)-H_K(u')=1.
\]
Since $H_C$ takes values in $[0,1]$, this implies that
$H_C(u)=1$ and $H_C(u')=0$, or equivalently,
$u\in C$ and $u'\in C^\circ$.
Taking the closures of the corresponding spherical caps
and using the fact that $C$ and $C^\circ$ are cones, we obtain
\[
 K\subseteq C,\qquad -K\subseteq C^\circ.
\]
Since $(-K)^\circ=K$, the second inclusion also implies
$C\subseteq K$. Thus $C=K$.
Conversely, every cone obtained from $\Lambda_d$ by an
orthogonal transformation attains equality.
\end{proof}

This proof uses only the spherical representation of mean
metric projections and the Lipschitz property of the function
$\beta_C(u)=\arccos\norm{\Pi_C(u)}$.
In particular, it does not rely on the extremal property of
circular cones at prescribed statistical dimension established
in Theorem~\ref{thm:mean-projection-fixed-statdim}.

\begin{proof}[Proof of Proposition~\ref{prop:lorentz-mean-exact}]
Write $x=(t,y)\in\R\times\R^{d-1}$. The axial component
of its projection onto the Lorentz cone is
\begin{equation}\label{eq:lorentz-projection-axis}
 \ip{e_1}{\Pi_{\Lambda_d}(t,y)}
 =\frac12\bigl(t+\max\{\abs t,\norm y\}\bigr).
\end{equation}
Indeed, this component is $t$ when $t\geq\norm y$, zero
when $t\leq-\norm y$, and $(t+\norm y)/2$ in between.
For a standard Gaussian vector $(T,G)$, symmetry eliminates
the transverse mean and $\E T=0$. Therefore
\[
 M_d=\frac12\E\max\{\abs T,\norm G\}.
\]
In dimension two the Lorentz cone can be obtained from the
nonnegative orthant by an orthogonal transformation. The mean
projection onto that orthant is $(1,1)/\sqrt{2\pi}$, giving
$M_2=1/\sqrt\pi$.

To compare consecutive dimensions, couple $G\in\R^{d-1}$
with an additional independent standard Gaussian variable $Z$.
Then $\norm{(G,Z)}\geq\norm G$, with strict inequality
almost surely. On the event $\{\norm G>\abs T\}$,
which has positive probability, the corresponding maximum
also increases strictly. Taking expectations proves
$M_{d+1}>M_d$.
\end{proof}

\subsection{Equality cases for the smallest positive norm of the mean projection}
\label{subsec:smallest-positive-mean-proof}

\begin{proof}[Proof of Proposition~\ref{prop:smallest-positive-mean}]
The argument applies in every dimension $d\geq1$.
Let $C$ be a closed convex cone that is not a linear subspace.
By \eqref{eq:mean-zero-subspace}, we have $m_C\neq0$.
Put $e=m_C/\norm{m_C}$.
By \eqref{eq:mean-cone-dual-membership},
$e\in C\cap(-C^\circ)$, so that
\[
 \R_+e\subseteq C\subseteq
 \{x\in\R^d:\ip{x}{e}\geq0\}.
\]

We first prove the lower bound on $\norm{m_C}$ by comparing
the components along $e$ of the metric projections onto $C$
and onto the ray $\R_+e$.
For every $x\in\R^d$, we claim that
\begin{equation}\label{eq:mean-gap-pointwise}
 \ip{e}{\Pi_C(x)}
 \geq\ip{e}{\Pi_{\R_+e}(x)}
 =\max\{0,\ip{e}{x}\}.
\end{equation}
Indeed, since $e\in-C^\circ$ and $\Pi_C(x)\in C$,
we have $\ip{e}{\Pi_C(x)}\geq0$.
On the other hand, by Moreau's decomposition,
\[
 \ip{e}{\Pi_C(x)}
 =\ip{e}{x}-\ip{e}{\Pi_{C^\circ}(x)}
 \geq\ip{e}{x},
\]
where the inequality follows from $e\in C$ and
$\Pi_{C^\circ}(x)\in C^\circ$.
Together, these two inequalities prove
\eqref{eq:mean-gap-pointwise}.
Taking Gaussian expectations, we obtain
\[
 \norm{m_C}
 =\ip{e}{m_C}
 =\E\ip{e}{\Pi_C(g)}
 \geq\E\max\{0,\ip{e}{g}\}
 =\frac1{\sqrt{2\pi}}.
\]
Here the last equality follows from the fact that $\ip{e}{g}$
is a standard Gaussian random variable.
This recovers the lower bound established in
\cite[Remark~5.7]{Kabluchko26CLT}.

We now characterize the equality cases.
Suppose that $\norm{m_C}=1/\sqrt{2\pi}$.
The difference between the two sides of
\eqref{eq:mean-gap-pointwise} is continuous, nonnegative,
and has Gaussian expectation zero.
Since Gaussian measure has full support, equality in
\eqref{eq:mean-gap-pointwise} must hold for every $x\in\R^d$.
In particular, for every $y\in e^\perp$, we have
\[
 \ip{e}{\Pi_C(y)}=\max\{0,\ip{e}{y}\}=0.
\]
Hence $\Pi_C(y)\in e^\perp$, and Moreau's decomposition gives
\[
 \Pi_{C^\circ}(y)=y-\Pi_C(y)\in e^\perp.
\]
Thus both metric projections preserve the hyperplane $e^\perp$.

We next show that the ray $\R_+e$ splits off as an orthogonal
summand of $C$, that is,
\begin{equation}\label{eq:mean-gap-ray-splitting}
 C=\R_+e\oplus K,
 \qquad K:=C\cap e^\perp.
\end{equation}
Take an arbitrary $x\in C$ and write $x=te+y$, where
$t=\ip{x}{e}\geq0$ and $y\in e^\perp$.
To prove the inclusion $C\subseteq\R_+e\oplus K$, it suffices
to show that $y\in C$.
Put $r=\Pi_{C^\circ}(y)$.
By the preceding argument, $r\in e^\perp$, and hence
$\ip{x}{r}=\ip{y}{r}$.
On the one hand, since $x\in C$ and $r\in C^\circ$, we have
$\ip{x}{r}\leq0$.
On the other hand, Moreau's orthogonal decomposition
$y=\Pi_C(y)+r$ gives $\ip{y}{r}=\norm{r}^2$.
Consequently,
\[
 0\geq\ip{x}{r}=\ip{y}{r}=\norm{r}^2,
\]
which implies that $r=0$ and thus $y=\Pi_C(y)\in C$.
This proves the inclusion $C\subseteq\R_+e\oplus K$.
The reverse inclusion follows from $e\in C$, $K\subseteq C$,
and the fact that $C$ is closed under addition.
We have thus proved \eqref{eq:mean-gap-ray-splitting}.

Finally, metric projection onto the orthogonal sum in
\eqref{eq:mean-gap-ray-splitting} separates into metric
projections onto its two summands.
Taking Gaussian expectations, we obtain
\[
 m_C=m_{\R_+e}+m_K
 =\frac{e}{\sqrt{2\pi}}+m_K,
\]
where $m_K$ is computed using a standard Gaussian vector in
$e^\perp$.
By our choice of $e$ and the equality assumption,
$m_C=e/\sqrt{2\pi}$, and hence $m_K=0$.
If $d\geq2$, \eqref{eq:mean-zero-subspace} implies that $K$
is a linear subspace of $e^\perp$.
If $d=1$, then $K=\{0\}$, giving the same conclusion.

Conversely, if $C=\R_+e\oplus L$, where $L\subseteq e^\perp$
is a linear subspace, the same decomposition of mean metric
projections yields
\[
 m_C=\frac{e}{\sqrt{2\pi}}+m_L
 =\frac{e}{\sqrt{2\pi}}.\qedhere
\]
\end{proof}

\section*{Declarations}

\subsection*{Statement on the use of artificial intelligence}
This paper grew out of an extended dialogue between the human
author and ChatGPT (GPT-6.2 and GPT-6) and is a natural continuation
of \cite{Kabluchko26CLT}. In that paper, the norm
$\norm{m_C}$ of the mean Gaussian metric projection $m_C$
was proposed as a measure of how far a closed convex cone
$C$ deviates from being a linear subspace. This naturally
led to the questions of which cones maximize $\norm{m_C}$
and which values of $m_C$ are attainable. Moreover, the
same paper established that $\norm{m_C}^2$ is comparable,
up to universal multiplicative constants, to the variance
of the conic intrinsic-volume random variable. This
motivated the corresponding extremal problem for the variance.

ChatGPT played a key role in the mathematical development
of the present paper. Its contributions included proposing
mathematical ideas and proof strategies, carrying out
calculations, deriving and checking identities and
inequalities, constructing examples, exploring possible
generalizations, identifying connections with related
results, researching relevant literature, and assisting
with the writing of the manuscript.

The work developed iteratively. The human author formulated
research questions, supplied mathematical direction and
additional ideas, questioned proposed arguments, suggested
alternative approaches, and made decisions concerning the
scope, structure, and exposition of the paper. Suggestions
generated by ChatGPT were critically examined, corrected,
refined, or omitted from the final manuscript. The
organization and exposition of the paper were developed
through repeated discussions and revisions. The human
author takes full responsibility for the mathematical
content of the final manuscript.

\subsection*{Acknowledgements}
This work was supported by the DFG under Germany's Excellence Strategy
EXC 2044/2--390685587, Mathematics M\"unster:
\emph{Dynamics-Geometry-Structure}  and by the DFG Research
Training Group \emph{Rigorous Analysis of Complex Random Systems}
(RTG 3027, Project Number 524444762).

\subsection*{Conflict of interest statement}
The author declares that he has no conflict of interest.

\subsection*{Data availability statement}
We do not analyze or generate any datasets.

\bibliographystyle{amsplain}
\bibliography{references}

\providecommand{\bysame}{\leavevmode\hbox to3em{\hrulefill}\thinspace}
\providecommand{\MR}{\relax\ifhmode\unskip\space\fi MR }
\providecommand{\MRhref}[2]{%
  \href{http://www.ams.org/mathscinet-getitem?mr=#1}{#2}
}
\providecommand{\href}[2]{#2}
\begin{thebibliography}{10}

\bibitem{Amelunxen11}
Dennis Amelunxen, \emph{Geometric analysis of the condition of the convex
  feasibility problem}, Ph.D. thesis, University of Paderborn, Paderborn, 2011.

\bibitem{Amelunxen18conivol}
\bysame, \emph{Conic intrinsic volumes and the (bivariate) chi-bar-squared
  distribution}, Vignette of the R package \texttt{conivol}, April 2018,
  Section ``Variance conjecture''.

\bibitem{AmelunxenLotz17}
Dennis Amelunxen and Martin Lotz, \emph{Intrinsic volumes of polyhedral cones:
  A combinatorial perspective}, Discrete Comput. Geom. \textbf{58} (2017),
  no.~2, 371--409.

\bibitem{ALMT14}
Dennis Amelunxen, Martin Lotz, Michael~B. McCoy, and Joel~A. Tropp,
  \emph{Living on the edge: Phase transitions in convex programs with random
  data}, Inf. Inference \textbf{3} (2014), no.~3, 224--294.

\bibitem{ChenGuanLiScheuer22}
Chuanqiang Chen, Pengfei Guan, Junfang Li, and Julian Scheuer, \emph{A
  fully-nonlinear flow and quermassintegral inequalities in the sphere}, Pure
  Appl. Math. Q. \textbf{18} (2022), no.~2, 437--461.

\bibitem{ChenSun22}
Min Chen and Jun Sun, \emph{{Alexandrov--Fenchel} type inequalities in the
  sphere}, Adv. Math. \textbf{397} (2022), 108203.

\bibitem{GaoHugSchneider03}
Fuchang Gao, Daniel Hug, and Rolf Schneider, \emph{Intrinsic volumes and polar
  sets in spherical space}, Math. Notae \textbf{41} (2003), 159--176, Volume
  dated 2001/02.

\bibitem{GNP17}
Larry Goldstein, Ivan Nourdin, and Giovanni Peccati, \emph{{Gaussian} phase
  transitions and conic intrinsic volumes: Steining the {Steiner} formula},
  Ann. Appl. Probab. \textbf{27} (2017), no.~1, 1--47.

\bibitem{Kabluchko26CLT}
Zakhar Kabluchko, \emph{Central limit theorems for conic intrinsic volumes and
  {Wiener} chaos analysis of convex cones}, Preprint, arXiv:2611.39126, 2026.

\bibitem{Lotz15}
Martin Lotz, \emph{Integral geometry and phase transitions in conic
  optimization}, Oberwolfach Rep. \textbf{12} (2015), no.~3, 2220--2223, Report
  No. 38/2015: Applied Harmonic Analysis and Sparse Approximation.

\bibitem{LuoWeiZhou26}
Tianci Luo, Yong Wei, and Rong Zhou, \emph{{Alexandrov--Fenchel} inequalities
  for convex domains in the sphere}, arXiv:2609.13829 [math.DG], 2026, Version
  1.

\bibitem{MakowskiScheuer16}
Matthias Makowski and Julian Scheuer, \emph{Rigidity results, inverse curvature
  flows and {Alexandrov--Fenchel} type inequalities in the sphere}, Asian J.
  Math. \textbf{20} (2016), no.~5, 869--892.

\bibitem{MarshallOlkinArnold11}
Albert~W. Marshall, Ingram Olkin, and Barry~C. Arnold, \emph{Inequalities:
  Theory of majorization and its applications}, 2nd ed., Springer Series in
  Statistics, Springer, New York, 2011.

\bibitem{MT14}
Michael~B. McCoy and Joel~A. Tropp, \emph{From {Steiner} formulas for cones to
  concentration of intrinsic volumes}, Discrete Comput. Geom. \textbf{51}
  (2014), no.~4, 926--963.

\bibitem{Schneider22}
Rolf Schneider, \emph{Convex cones: Geometry and probability}, Lecture Notes in
  Mathematics, vol. 2319, Springer, Cham, 2022.

\bibitem{SchneiderWeil08}
Rolf Schneider and Wolfgang Weil, \emph{Stochastic and integral geometry},
  Probability and Its Applications, Springer, Berlin, Heidelberg, 2008.

\bibitem{ShakedShanthikumar07}
Moshe Shaked and J.~George Shanthikumar, \emph{Stochastic orders}, Springer
  Series in Statistics, Springer, New York, 2007.

\bibitem{Solanes06}
Gil Solanes, \emph{Integral geometry and the {Gauss--Bonnet} theorem in
  constant curvature spaces}, Trans. Amer. Math. Soc. \textbf{358} (2006),
  no.~3, 1105--1115.

\bibitem{Vershynin18}
Roman Vershynin, \emph{High-dimensional probability: An introduction with
  applications in data science}, first ed., Cambridge Series in Statistical and
  Probabilistic Mathematics, vol.~47, Cambridge University Press, Cambridge,
  2018.

\end{thebibliography}

\end{document}